\documentclass{article}
\usepackage[T1]{fontenc}
\usepackage{titlesec}
\usepackage[utf8]{inputenc}
\usepackage{amsmath}
\usepackage{amssymb}
\usepackage{amsfonts}
\usepackage{amsthm}
\usepackage{geometry}
\usepackage{babel}
\usepackage{xcolor}
\newtheorem{lemma}{Lemma}
\newtheorem{theorem}{Theorem}
\newtheorem{proposition}{Proposition}

\numberwithin{equation}{section}
\usepackage{url}
\usepackage[hidelinks]{hyperref}

\title{PhD}
\author{}
\date{January 2021}

\begin{document}

%\color{purple}
\begin{center}
    \textbf{On Sample Covariance Matrices and Wigner's Semicircle Law}
\end{center}

\begin{center}
     Simona Diaconu\footnote{Courant Institute, New York University, simona.diaconu@nyu.edu}
\end{center}

\begin{abstract}
Let \(X \in \mathbb{R}^{p \times n}\) have independent entries with \(\mathbb{E}[X_{ij}]=0,\mathbb{E}[X^2_{ij}]=1\) for \(1 \leq i \leq p, 1 \leq j \leq n,\) and consider the empirical spectral distribution of the sample covariance matrix \(S=\frac{1}{n}XX^T.\) In \(1967,\) Marchenko and Pastur pioneered the study of \textit{the random matrix theory regime}, i.e., \(p/n \to \gamma \in~(0,\infty),\) and their results have marked the start of extensive investigations that continue up to this day, one striking line of work being a detailed characterization of the joint asymptotic behavior of the eigenvalues of \(S\) as well of that of its eigenvectors. This paper treats \textit{the high-dimension low-sample regime}, i.e., \(p/n \to \infty,\) and shows that so long as the entries of \(X\) have all moments finite, the empirical spectral distribution of a normalized version of \(S,\)
\(\Tilde{S}=\sqrt{\frac{p}{n}} \cdot (\frac{1}{p}X^TX-I),\) converges almost surely to the semicircle law. The motivation for this result is the universality displayed by shrinkage estimators in the spiked version of this regime, property showcased by a recent work of Donoho and Feldman. This feature suggests that for these models, there might be plenty of interesting properties that have yet to be uncovered. 
\end{abstract}

%\tableofcontents

\section{Introduction}

Covariance matrices naturally arise in a myriad of disciplines (finance, statistics, physics, etc.) and have continued to be carefully scrutinized ever since John Wishart~[\ref{wishart}] introduced them in \(1928,\) his main
motivation being multivariate populations, i.e., observations or measurements. The most common framework consists of \(n\) independent copies of a centered random vector \(X_0 \in \mathbb{R}^p,\) stacked as the columns of a matrix \(X \in \mathbb{R}^{p \times n}\) with its sample covariance matrix given by \(S=\frac{1}{n}XX^T.\) The empirical spectral distribution of \(S\) is the function \(F_{S}:\mathbb{R} \to [0,1],\)
\[F_S(x)=\frac{1}{p}\sum_{1 \leq j \leq p}{\chi_{x \geq \lambda_j(S)}},\]
where \(\lambda_1(S) \geq \lambda_2(S) \geq ... \geq \lambda_p(S)\) are the eigenvalues of \(S.\) The asymptotic behavior of this function has been extensively studied, and \(F_S\) itself remains an object of interest due to its ability not only of capturing the global behavior of eigenspectrum, but also of encapsulating local features such as the asymptotics of the largest as well as of smallest eigenvalues (e.g., Bai and Yin~[\ref{baiyin}], Bai and Silverstein~[\ref{baisilv1s}],~[\ref{baisilv2s}], Bai et al.~[\ref{baietal}]). The relation between the dimensions \(n\) and \(p\) oftentimes falls within one of three categories,

\(1.\) \textit{classical}: \(p\) fixed, \(n \to \infty\) (Anderson~[\ref{anderson}]),

\(2.\) \textit{random matrix theory}: \(\frac{p}{n} \to \gamma \in (0,\infty),\)

\(3.\) \textit{high-dimensional low-sample size}: \(\frac{p}{n} \to \infty\) (Ahn et al.~[\ref{ahn}], Hall et al.~[\ref{hall}], Jung and Marron~[\ref{jung}], etc.).\(\newline\)
The classical regime is fully understood via the central limit theorem (under a finite second moment assumption, \(S \xrightarrow[]{a.s.} \mathbb{E}[X_0X_0^T]\)), and the two remaining regimes are still analyzed nowadays. The seminal work [\ref{marchenkopastur}] by Marchenko and Pastur marked the dawn of comprehending the random matrix theory regime. The authors give therein sufficient conditions on %the structure of 
Hermitian matrices that guarantee the weak convergence of their empirical spectral distributions to deterministic measures in probability, a characterization that in particular yields the asymptotic behavior of \(F_S\) when the entries of \(X_0\) are i.i.d. with a finite fourth moment. Several subsequent papers relaxed the aforesaid assumptions on the entries of \(X_0,\) and it is now known that so long as the entries of \(X_0\) are i.i.d. with second moment \(1,\) the empirical spectral distribution of \(S\) converges almost surely to the Marchenko-Pastur law %\footnote{Named after the authors of the seminal paper \ref{marchenkopastur}.} 
with parameter \(\gamma,\) i.e., the probability measure \(\mu_{\gamma}\) with cumulative distribution\footnote{See subchapter \(3.1\) in Bai and Silverstein~[\ref{baisilvbook}] for details.}
\begin{equation}\tag{\(MP\)}\label{mplaws}
    F_\gamma(x)=(1-\frac{1}{\gamma})\chi_{x \geq 0,\gamma>1}+\int_{-\infty}^{x}{p_{\gamma}(y)dy}, \hspace{0.3cm} 
    p_{\gamma}(y)=\frac{\sqrt{((1+\sqrt{\gamma})^2-y)_{+} \cdot (y-(1-\sqrt{\gamma})^2)_{+}}}{2\pi \gamma y} \cdot \chi_{y>0},
\end{equation}
where \(x_{+}:=\max{(x,0)}.\) Furthermore, both the identically distributed and the independence assumptions can be relaxed: see, for instance, Bai and Silverstein~[\ref{baisilvbook}] (theorem \(3.10\)) for the former, as well as  Götze and Tikhomirov~[\ref{gotze1}],~[\ref{gotze2}], Bai and Zhou~[\ref{baizhou}], Bryson et al.~[\ref{bryson}] for the latter. 
\par
Consider now the high-dimensional low-sample regime (also referred to as the disproportional-growth asymptotic framework in Donoho and Feldman~[\ref{donoho}]), and take
\[p=p(n), \hspace{0.5cm} \gamma_n=\frac{p}{n} \to \gamma=\infty.\]
On the one hand, the asymptotic behavior of \(F_S\) is immediate: it converges almost surely to the probability measure supported at \(0\) insofar as
\[1 \geq F_S(x) \geq \frac{p-n}{p}=1-\frac{n}{p}=1-\frac{1}{\gamma_n} \hspace{0.5cm} (x \geq 0), \hspace{1cm} F_S(x)=0 \hspace{0.5cm} (x<0)\]
from \(rank(S) \leq n\) yielding that at least \(p-n\) of the eigenvalues of \(S\) vanish. On the other hand, under an additional normalization, a less trivial limit can be shown to hold: replace the sample covariance matrix
\[S=S(n)=\frac{1}{n}XX^T \in \mathbb{R}^{p \times p}\]
by
\begin{equation}\label{stilde}
    \Tilde{S}=\Tilde{S}(n)=\sqrt{\frac{p}{n}} \cdot (\frac{1}{p}X^TX-I) \in \mathbb{R}^{n \times n}.
\end{equation}
A heuristic for this transformation is as follows. The support of the Marchenko-Pastur law with parameter \(\gamma \in (0,\infty)\) is 
\[[(1-\sqrt{\gamma})^2,(1+\sqrt{\gamma})^2]\] 
(there is a \(1-1/\gamma\) mass at \(0\) when \(\gamma>1,\) which also points to the result above on \(F_S\) by letting \(\gamma \to \infty\)), giving rise to the scaling in (\ref{stilde}) via the duality between \(XX^T\) and \(X^TX\) alongside
\[1\pm{\gamma_n^{1/2}}=\pm{\gamma_n^{1/2}} \cdot (1\pm{\gamma_n^{-1/2}}),  \hspace{0.5cm} \lim_{\gamma_n \to \infty}{\gamma_n^{1/2} \cdot ((1\pm{\gamma_n^{-1/2}})^2-1)}=\pm{2}.\]
It must be mentioned that yet another reason behind the scaling in (\ref{stilde}) is provided by free probability theory: loosely speaking, the free central limit theorem states that %the empirical spectral distribution of 
\[\frac{1}{\sqrt{m}}(a_1+...+a_m)\] 
converges in distribution to a semicircle law as \(m \to \infty\) when \((a_j)_{j \in \mathbb{N}}\) are freely independent, centered and have fixed variance (see Theorem~\ref{th2} below for a complete statement). Furthermore, this lens not only suggests that the empirical spectral distribution of \(\Tilde{S}\) converges, but also hints to the limit, the semicircle law \(\rho,\) the probability measure given by
\begin{equation}\label{semicirc}\tag{SCL}
    d\rho(x)=\rho_1(x)dx, \hspace{0.5cm} \rho_1(x)=\frac{1}{2\pi}\sqrt{(4-x^2)_{+}}.
\end{equation}
\par
This work justifies the aforesaid result for all rates of divergence of \(\gamma_n\) to infinity. (It must be said that when \(p\) grows polynomially in \(n,\) i.e., \(p/n^t \to 1, t>1,\) Li et al.~[\ref{p1r}] make this claim: however, the proof appears to be currently unavailable.) %\textcolor{red}{n by p for x entries}

\begin{theorem}\label{th1}
Suppose \(X \in \mathbb{R}^{p \times n}\) is a random matrix whose entries are independent and satisfy
\[\mathbb{E}[X_{ij}]=0, \hspace{0.5cm} \mathbb{E}[X^2_{ij}]=1, \hspace{0.5cm } \mathbb{E}[X_{ij}^{2k}] \leq C(k)<\infty \hspace{0.5cm} (1 \leq i \leq p, \hspace{0.05cm} 1 \leq j \leq n, \hspace{0.05cm} k \in \mathbb{N}).\]
Then as \(\min{(\frac{p}{n},n)} \to \infty,\) the empirical spectral distribution of \(\Tilde{S}=\sqrt{\frac{p}{n}} \cdot (\frac{1}{p}X^TX-I)\) converges almost surely to the semicircle law \(\rho.\) %given by (\ref{semicirc}).
\end{theorem}

Theorem~\ref{th1} is justified via the method of moments: the moments of the empirical spectral distributions of interest are shown to converge almost surely to those of the semicircle law (a sufficient property since the semicircle law satisfies Carleman's condition), a rationale primarily motivated by the combinatorial proof of the free central limit theorem as presented in Nica and Speicher~[\ref{nicasp}] (see Theorem~\ref{th2} in section~\ref{sect1}). A crucial difference between the method of moments usually employed in random matrix theory and its variant in free probability is that the main sources of randomness in the former are entries of a random matrix, whereas in the latter are random matrices. This distinction is fundamental, and it explains why the proofs below are built on the behavior of products of traces of several random matrices (Propositions~\ref{proptr} and \ref{proptr4}). It must be said that although several matrix models have been considered in the context of free probability (see, for instance, Lectures \(22,\) \(23\) in Nica and Speicher~[\ref{nicasp}] for Wigner matrices with Gaussian entries and Haar distributed orthogonal matrices, respectively, as well as Hochstättler et al.~[\ref{depstruct}] for the Curie-Weis model), there seems to be no result that applies directly to the current setting. 
\par
A note on the moment condition
\begin{equation}\label{momcondd}
    \mathbb{E}[X_{ij}^{2k}] \leq C(k)<\infty \hspace{0.5cm} (1 \leq i \leq p, \hspace{0.05cm} 1 \leq j \leq n, \hspace{0.05cm} k \in \mathbb{N})
\end{equation}
is in order. In the random matrix theory regime, i.e., \(\frac{p}{n} \to \gamma \in (0,\infty),\) a finite second moment suffices, the common argument behind this being an inequality involving Lévy distance (see, for instance, appendix \(A\) in Bai and Silverstein~[\ref{baisilvbook}], especially corollary \(A.42\)). In this case, %a direct use of this result %inequality to \(\tilde{S}\) after truncating the entries of \(X\)
a direct application of this result to \(\tilde{S}\) after truncating the entries of \(X\) yields a bound of order \(\frac{p}{n},\) and despite (\ref{momcondd}) being likely suboptimal, relaxing it will not be pursued in this paper (the \(4^{th}\) moments being uniformly bounded might suffice by employing a truncation of the entries of \(X\) at \(C\sqrt{\frac{p}{n}}\) and letting \(C \to \infty;\) nevertheless, for arbitrary \(k \in \mathbb{N},\) the \(k^{th}\) moments of the entries will no longer be uniformly bounded and boundedness plays an essential role in the arguments below).
\par
Additionally, it must be said that a potentially interesting question that could be approached by extending the methods in this work is related to the \text{linear spectral statistics} of \(\Tilde{S},\) i.e., \(\frac{1}{n}\sum_{1 \leq i \leq n}{f(\lambda_i(\Tilde{S}))},\) particularly \(f(x)=x^k\) for \(k \in \mathbb{N}.\) In the random matrix theory regime, for any fixed \(k \in \mathbb{N},\)
\[tr(S^k)-\mathbb{E}[tr(S^k)]\]
converges in distribution to a normal random variable when the entries of \(X\) are i.i.d. with \(\mathbb{E}[X_{11}^4]=3\) (this is a special case of theorem \(1.1\) in Bai and Silverstein~[\ref{baisilvold}] with an even larger class of models covered in Zheng et al.~[\ref{bainew}]), and the fourth moment condition is, up to an extent, necessary (the claim can be false when this condition fails to hold: see Zheng et al.~[\ref{bainew}] for more details). The natural analog in this case would be whether
\[tr(\Tilde{S}^k)-\mathbb{E}[tr(\Tilde{S}^k)]\]
%giving rise to the question of whether it 
converges in distribution or not, and if so, what the limit is. Proposition~\ref{proptr4} easily yields that the moments of
\[tr(\Tilde{S}_o^k)-\mathbb{E}[tr(\Tilde{S}_o^k)]\]
are bounded uniformly in \(n\) (\(\Tilde{S}_o\) is the off-diagonal component of \(\Tilde{S},\) i.e., \(\Tilde{S}_o=(\Tilde{S}_{ij}\chi_{i \ne j})_{1 \leq i,j \leq n}\)). However, their limiting behavior is not immediate, and the diagonal entries of \(\Tilde{S}\) might make a nonnegligible contribution (as they do in the case \(k=1\)). This question, not pursued here, is left to future research.
\par
The remainder of the paper is organized as follows. Section~\ref{sect1} consists of the proof of Theorem~\ref{th1} contingent on Propositions~\ref{proptr} and \ref{proptr4}. Section~\ref{sect3} justifies the two aforesaid results under an additional assumption, the entries of \(X\) being symmetric: this condition shifts the focus from the entries \((X_{ij})_{i,j}\) to the interaction of the random matrices appearing in the products of interest. Lastly, section~\ref{removesym} shows how symmetry can be discarded: the extension of the proofs for symmetric distributions to ones with finite moments is not immediate, and a (new sublinear) operator on polynomial rings is introduced, \(\mathbb{E}_{+}.\) This operator, up to a great extent, substitutes expectation (as well as its absolute value) and is meant to deal with uncentered products of traces, its main merit being replacing a key property of independent symmetric random variables, any expectation of products of their powers being nonnegative. Besides, the operator \(\mathbb{E}_{+}\) could be a new avenue to deal with random variables that are not symmetric, one that could work when standard symmetrization arguments (such as introducing random signs) fail.
\vspace{0.5cm}
\newline
\textit{Note:} By a slight abuse of notation, all constants below depending on \(k \in \mathbb{N}\) are denoted by \(C(k).\) Their values can change from line to line, and to keep notation light, no subscripts are added when two such values are not used within the same equation or inequality (their value is immaterial, their existence sufficing for the results they appear in).

\section{Empirical Spectral Distributions}\label{sect1}

This section consists of the proof of Theorem~\ref{th1}. Suppose the assumptions therein hold, and let 
\[\gamma_n=\frac{p}{n} \to \infty, \hspace{0.5cm} q=q(n)=2n,\hspace{0.5cm} m=m(n)=\lfloor \frac{p}{q} \rfloor, \hspace{0.5cm}  r=r(n)=p-qm\]
(\(q=q(n)=\lfloor \alpha n \rfloor\) for \(\alpha>0\) would work equally well). This gives
\[\Tilde{S}=\sqrt{\frac{p}{n}} \cdot (\frac{1}{p}X^TX-I)=\frac{1}{\sqrt{pn}}(X^TX-pI)=\sqrt{\frac{qm}{p}} \cdot \frac{1}{\sqrt{m}}(A_1+...+A_m+\overline{A}_{m+1}),\]
where \((X_l)_{1 \leq l \leq p} \subset \mathbb{R}^n\) are the rows of \(X,\) and
\[A_j=\frac{1}{\sqrt{qn}} \sum_{(j-1)q<l\leq jq}{(X_lX_l^T-I)} \hspace{0.5cm} (1 \leq j \leq m), \hspace{0.5cm} \overline{A}_{m+1}=\frac{1}{\sqrt{qn}} \sum_{mq<l\leq p}{(X_lX_l^T-I)}.\]
Because
\(\sqrt{\frac{qm}{p}} \to 1\)
from 
\[0 \leq 1-\frac{qm}{p}=\frac{q}{p} \cdot \{\frac{p}{q}\} \leq \frac{q}{p}=\frac{2n}{p}=\frac{2}{\gamma_n},\]
it suffices to show that as \(m=m(n) \to \infty,\) the empirical spectral distribution of 
\begin{equation}\label{sm}
    \overline{S}_m=\frac{1}{\sqrt{m}}(A_1+...+A_m)
\end{equation}
converges almost surely to the semicircle law because \(m \geq \frac{p}{q}-1=\frac{\gamma_n}{2}-1,\) and
\[\frac{1}{\sqrt{m}}(A_1+...+A_m) \preccurlyeq \frac{1}{\sqrt{m}}(A_1+...+A_m+\overline{A}_{m+1}) \preccurlyeq \sqrt{1+\frac{1}{m}} \cdot \frac{1}{\sqrt{m+1}}(A_1+...+A_m+A_{m+1}),\]
where \(A \preccurlyeq B\) if \(B-A\) is a positive semidefinite matrix, and \(A_{m+1}\overset{d}{=}A_1\) is independent of \(A_1,A_2,\hspace{0.05cm}...\hspace{0.05cm},A_m.\)
\par
The empirical spectral distribution of 
\[B_j=\frac{1}{q}\sum_{(j-1)q<l\leq jq}{X_lX_l^T}\]
converges almost surely to the Marchenko-Pastur law with parameter \(\gamma_0=2.\) Since
\[A_j=\frac{1}{\sqrt{qn}} \sum_{(j-1)q<l\leq jq}{(X_lX_l^T-I)}=\frac{q}{\sqrt{qn}}(B_j-I)=\sqrt{2}(B_j-I),\]
it follows that \(\lambda_l(A_j)=\sqrt{2}(\lambda_l(B_j)-1),\) which in turn suggests that 
\begin{equation}\label{weakk}
    \mathbb{E}[tr(A_j^k)] \leq nC(k)
\end{equation}
for some \(C(k)<\infty\) and all fixed \(k \in \mathbb{N}\) via the heuristic \(\frac{1}{n}tr(B_j^k) \approx \int_{0}^{\infty}{x^kdF_{\gamma_0}(x)}.\) %Although a stronger version of (\ref{weakk}) is known to hold when the entries of \(X\) are subgaussian, 
%\[\mathbb{E}[tr(B_j^k)]=nC_{k/2}(\chi_{2|k}+o(1))\] 
%for the Catalan numbers \(C_l=\frac{1}{l+1}\binom{2l}{l},\) 
It will be shown below that indeed (\ref{weakk}) holds with \(C(k)=C(k,\rho_k)<\infty\) so long as
\[\max_{1 \leq i \leq p, 1 \leq j \leq n}{\mathbb{E}[X_{ij}^{2k}]} \leq \rho_k<\infty.\] 
\par
Before proceeding with the proof of the above claim on the empirical spectral distribution of \(\overline{S}_m,\) a discussion on the free central limit theorem is in order. As mentioned in the introduction, the statement on \(\tilde{S}\) (equivalent to the same property for \(\overline{S}_m\)) is based on this result, and the proof of the latter suggests an approach for the former. Begin by recalling its statement (theorem \(8.10\)) from Nica and Speicher~[\ref{nicasp}] (keep the notation therein).

\begin{theorem}[Free Central Limit Theorem]\label{th2}
    Let \((\mathcal{A},\phi)\) be a \(*\)-probability space, and \((a_n)_{n \in \mathbb{N}} \subset \mathcal{A}\) freely independent and identically distributed self-adjoint random variables. Assume \(\phi(a_n)=0,\phi(a_n^2)=\sigma^2>0.\) Then
    \[\frac{1}{\sqrt{n}}(a_1+a_2+...+a_n)\]
    converges in distribution to the semicircle law with variance parameter \(\sigma^2.\) 
\end{theorem}

Similarly to Lindeberg's classical central limit theorem, it can be seen that \(\mathcal{A},\phi\) can depend on \(n\) insofar as the desired convergence, by definition, amounts to 
\[\phi(\frac{1}{n^{k/2}}(a_1+a_2+...+a_n)^k) \to \int_{\mathbb{R}}{x^kd\rho_a(x)} \hspace{0.5cm} (k \in \mathbb{N}),\] 
where \(\rho_a\) is the claimed limit, and in the current case, \(\mathcal{A}=\mathcal{A}_n\) is the algebra formed by symmetric random matrices of dimension \(n\) equipped with \(\phi(A)=\phi_n(A)=\frac{1}{n}\mathbb{E}[tr(A)]\) for \(A \in \mathcal{A}_n.\) Notice that for the matrices defined above by (\ref{sm}),
\begin{equation}\label{claimm}
    \phi(\overline{S}_m)=\frac{1}{n}\mathbb{E}[tr(\overline{S}_m)]=0, \hspace{0.5cm} \phi(\overline{S}_m^2)=\frac{1}{n}\mathbb{E}[tr(\overline{S}_m^2)]=1+o(1):
\end{equation}
the first identity is clear from the definitions of \(\overline{S}_m\) and \((A_j)_{1 \leq j \leq m},\) while the second is due to
\[\frac{1}{n}\mathbb{E}[tr(\overline{S}_m^2)]=\frac{1}{n} \cdot \frac{1}{m}\sum_{1 \leq l \leq m, 1 \leq i,j \leq n}{\mathbb{E}[(A_{l})_{ij}^2]}=\frac{1}{nm} \cdot m \cdot (n(n-1) \cdot \frac{1}{n}+n\cdot \frac{1}{n} O(\max_{1 \leq i \leq p,1 \leq j \leq n}{\mathbb{E}[X_{ij}^4]}))=1+o(1)\]
by using that \((A_l)_{1 \leq l \leq m}\) are independent, have centered entries, and  
\begin{equation}\label{expp}
    \mathbb{E}[(A_{l})_{ij}^2]=\frac{1}{nq}\mathbb{E}[(\sum_{(l-1)q< s \leq lq}{X_{si}X_{sj}})^2]=\frac{1}{n} \hspace{0.5cm} (i \neq j),
\end{equation}
\[\mathbb{E}[(A_{l})_{ii}^2]=\frac{1}{nq}\mathbb{E}[(\sum_{(l-1)q< s \leq lq}{(X^2_{si}-1)})^2]=O(\frac{1}{n}\max_{1 \leq s \leq p,1 \leq j \leq n}{\mathbb{E}[X_{sj}^4]}).\] 
The identities in (\ref{claimm}) thus suggest that the limit should be the classical/standard semicircle law given by (\ref{semicirc}) and corresponding to \(\sigma=1\) in Theorem~\ref{th2} (see remark \(2.17\) in Nica and Speicher~[\ref{nicasp}] for a discussion on semicircular laws). Nonetheless, a key difference between \((a_j)_{1 \leq j \leq n}\) and \((A_j)_{1 \leq j \leq n}\) is that the latter are not even asymptotically freely independent, which would amount to
\begin{equation}\label{freeind}
    \phi(A_{j_1}A_{j_2}\hspace{0.05cm} ... \hspace{0.05cm}A_{j_k})=o(1)
\end{equation}
for any \(k\) fixed, and \(j_1 \neq j_2 \ne ... \ne j_k.\) To see this, let \((j_1,j_2,j_3,j_4)=(1,2,1,2),\) for which
\[\phi(A_{1}A_{2}A_1A_2) \geq 1-\frac{2}{n}\]
since
\[\frac{1}{n}\sum_{1 \leq i,j \leq n}{\mathbb{E}[(A_1A_2)_{ij}^2]} =\frac{1}{n}\sum_{1 \leq i,j \leq n}{\mathbb{E}[(\sum_{1 \leq k \leq n}{(A_1)_{ik}(A_2)_{kj}})^2]} \geq \frac{1}{n} \cdot n^2\cdot (n-2) \cdot \frac{1}{n} \cdot \frac{1}{n}=1-\frac{2}{n}\]
by using that \(A_1,A_2\) are independent, (\ref{expp}), and \(\mathbb{E}[(A_1)_{ik_1}(A_1)_{ik_2}]=0\) for \(k_1 \ne k_2, 1 \leq i \leq n.\) 
\par
Despite the aforesaid discrepancy, the proof of Theorem~\ref{th2} can be adapted to show that for \(k \in \mathbb{N}\) fixed,
\[\phi(\overline{S}_m^k)=\frac{1}{n}\mathbb{E}[tr(\overline{S}^k_m)] \to C_{k/2}\chi_{2|k}=\int_{\mathbb{R}}{x^kd\rho(x)}\]
as \(m \to \infty\) (the combinatorial analysis holds in the current case almost verbatim), and to conclude the almost sure convergence, a bound on the variance will be employed, 
\[Var(\phi(\overline{S}_m^k)) \leq \frac{C(k)}{n^2}.\]
The proof of both results will rely on a weaker version of (\ref{freeind}),
\[|\phi(A_{j_1,o}A_{j_2,o}\hspace{0.05cm} ... \hspace{0.05cm}A_{j_k,o})| \leq C(k)\]
for \(A_{j,o}:=((A_j)_{i_1i_2}\chi_{i_1\ne i_2})_{1 \leq i_1,i_2, \leq n},\) \(k \in \mathbb{N},\) and \textit{any} \(j_1, j_2, \hspace{0.05cm} ... \hspace{0.05cm}, j_k\) (this inequality is discussed in subsection~\ref{subsect1}). Lastly, as expounded in Nica and Speicher~[\ref{nicasp}] (see remarks after the statement of the theorem), the identically distributed assumption in Theorem~\ref{th2} can be replaced by any moment being uniformly bounded,
\[\sup_{n \in \mathbb{N}}{\phi(a_n^{2k})}<\infty\]
for any \(k \in \mathbb{N},\) and in the current case, this is substituted by \(\mathbb{E}[X_{ij}^{2k}] \leq C(k)<\infty.\)
\vspace{0.2cm}
\par
Return now to \(\overline{S}_m:\) begin by noting that the empirical spectral distribution of
\[\overline{S}_m=\frac{1}{\sqrt{m}}(A_1+...+A_m)\]
and that of its off-diagonal component,
\begin{equation}\label{sumo}
    \overline{S}_{m,o}=\frac{1}{\sqrt{m}}(A_{1,o}+...+A_{m,o})
\end{equation}
where \(A_{j,o}=((A_j)_{i_1i_2}\chi_{i_1\ne i_2})_{1 \leq i_1,i_2 \leq n},\) have the same almost sure limit (contingent on one of them existing), whereby it suffices to prove that
\begin{equation}\label{conv2}
    \forall k \in \mathbb{N}, \hspace{0.5cm} \frac{1}{n}tr(\overline{S}_{m,o}^k) \xrightarrow[]{a.s.} C_{k/2}\chi_{2|k},
\end{equation}
for the Catalan numbers \((C_l)_{l \in \mathbb{N}}, C_l=\frac{1}{l+1}\binom{2l}{l},\) as this will entail that the empirical spectral distribution of \(\overline{S}_{m,o}\) converges almost surely to the semicircle law (the latter has moments \((C_{k/2}\chi_{2|k})_{k \in \mathbb{N}}\) and satisfies Carleman's condition, \(\sum_{k \in \mathbb{N}}{C_{k}^{-\frac{1}{2k}}}=\infty\)). The aforesaid relation between \(\overline{S}_m\) and \(\overline{S}_{m,o}\) is a consequence of
\begin{equation}\label{conv3}
    \epsilon_m:=||\overline{S}_m-\overline{S}_{m,o}|| \xrightarrow[]{a.s.} 0
\end{equation}
insofar as this will provide
\[|\frac{1}{n}tr(\overline{S}_{m,o}^k)-\frac{1}{n}tr(\overline{S}_{m}^k)|=\frac{1}{n}|\sum_{1 \leq i \leq n}{(\lambda^k_i(\overline{S}_{m,o})-\lambda^k_i(\overline{S}_{m}))}| \leq\]
\[\leq \frac{1}{n}\sum_{1 \leq i \leq n}{|\lambda_i(\overline{S}_{m,o})-\lambda_i(\overline{S}_{m})| \cdot k\cdot 2^{k-1}(|\lambda_i(\overline{S}_{m,o})|^{k-1}+|\lambda_i(\overline{S}_{m,o})-\lambda_i(\overline{S}_{m})|^{k-1})} \leq\]
\[\leq \frac{2^{k}k}{n} \cdot \epsilon_m \sum_{1 \leq i \leq n}{(|\lambda_i(\overline{S}_{m,o})|^{k-1}+\epsilon_m^{k-1})} \leq 2^kk \cdot \epsilon_m \cdot \frac{1}{n}\sum_{1 \leq i \leq n}{(1+\lambda^{2k-2}_i(\overline{S}_{m,o}))}+2^kk \cdot \epsilon_m^k \xrightarrow[]{a.s.} 0\]
from 
\[|a^k-b^k|=|a-b| \cdot |\sum_{0 \leq l \leq k-1}{a^lb^{k-l}}| \leq |a-b| \cdot k \cdot (\max{(|a|,|b|)})^{k-1} \leq \]
\[\leq |a-b| \cdot k \cdot (|a|+|b-a|)^{k-1} \leq |a-b| \cdot k \cdot 2^{k-1} (|a|^{k-1}+|b-a|^{k-1}),\] 
\(|\lambda_i(A)-\lambda_i(B)| \leq ||A-B||,x \leq x^2+1,\) and 
\(\frac{1}{n}\sum_{1 \leq i \leq n}{(1+\lambda^{2k-2}_i(\overline{S}_{m,o}))} \xrightarrow[]{a.s.} 1+C_{k-1}\) 
(a special case of (\ref{conv2})). The convergence (\ref{conv3}) is justified as follows: 
\[\epsilon_m=||\overline{S}_m-\overline{S}_{m,o}||=\max_{1 \leq i \leq n}{\frac{1}{\sqrt{mqn}}|\sum_{1 \leq s \leq mq}{(X_{si}^2-1)}|}:=\max_{1 \leq i \leq n}{Y_{i}},\]
which converges almost surely to \(0\) via 
\begin{equation}\label{bdem}
    \mathbb{P}(\epsilon_m \geq \epsilon) \leq n\epsilon^{-6}\max_{1 \leq i \leq n}{\mathbb{E}[Y_i^6]} \leq C\epsilon^{-6} \cdot n^{-2} \hspace{0.5cm} (\epsilon>0)
\end{equation}
and the first Borel-Cantelli lemma \(-\) (\ref{bdem}) follows from
\[\mathbb{E}[Y_i^6]=\mathbb{E}[\frac{1}{(mqn)^3}(\sum_{1 \leq s \leq mq}{(X_{si}^2-1)})^6]=O(n^{-3}\max_{1 \leq s \leq p, 1 \leq j \leq n}{\mathbb{E}[X_{sj}^{12}]}).\]
\par
What is left is (\ref{conv2}): this will be a consequence of
\begin{equation}\label{need1}
    \frac{1}{n}\mathbb{E}[tr(\overline{S}_{m,o}^k)] \to C_{k/2}\chi_{2|k}
\end{equation}
\begin{equation}\label{need2}
    \mathbb{E}[(\frac{1}{n}tr(\overline{S}_{m,o}^k)-\frac{1}{n}\mathbb{E}[tr(\overline{S}_{m,o}^k)])^2] \leq \frac{C(k)}{n^2}
\end{equation}
for some \(C(k)<\infty,\) alongside the first Borel-Cantelli lemma. The case \(k=1\) is immediate from \(tr(\overline{S}_{m,o})=0,\) and \(k \geq 2\) will be analyzed next.  
\par
The rest of the section is organized as follows. Subsections~\ref{subsect1} and \ref{subsect2} justify (\ref{need1}) and (\ref{need2}), respectively.
The key results in the arguments behind them are Propositions~\ref{proptr} and \ref{proptr4}, whose proofs are contained in
sections~\ref{sect3} (under an additional assumption) and \ref{removesym} (in full generality). The reasons for this two-stage argument will become apparent in section~\ref{sect3}.

\subsection{First Moment}\label{subsect1}

Suppose \(k \geq 2:\) linearity of trace and (\ref{sumo}) yield
%\begin{equation}\label{treq}
\[\frac{1}{n}\mathbb{E}[tr(\overline{S}_{m,o}^k)]=m^{-k/2}\sum_{(i_1,i_2,\hspace{0.05cm}...\hspace{0.05cm},i_k) \in \{1,2,\hspace{0.05cm}...\hspace{0.05cm},m\}^k}{\frac{1}{n}\mathbb{E}[tr(A_{i_1,o}A_{i_2,o}...A_{i_k,o})]},\]
whereby the goal is proving
\begin{equation}\label{relab}
    m^{-k/2}\sum_{(i_1,i_2,\hspace{0.05cm}...\hspace{0.05cm},i_k) \in \{1,2,\hspace{0.05cm}...\hspace{0.05cm},m\}^k}{\frac{1}{n}\mathbb{E}[tr(A_{i_1,o}A_{i_2,o}...A_{i_k,o})]} \to C_{k/2}\chi_{2|k}
\end{equation}
as \(\min{(m,n)} \to \infty.\) A vital tool in the forthcoming argument is the boundedness of the terms in (\ref{relab}). Proposition~\ref{proptr} below deals with a larger class of expectations involving traces, an additional degree of generality that makes justifying its statement amenable to induction (its proof is contained in section~\ref{sect3}). 

\begin{proposition}\label{proptr}
Suppose \((A_{ji})_{1 \leq j \leq L, 1 \leq i \leq s_j} \subset \{A_{1,o},A_{2,o},\hspace{0.05cm}...\hspace{0.05cm},A_{m,o}\}.\) Then
\begin{equation}\label{eqtr}
    |\mathbb{E}[tr(A_{11}A_{12}...A_{1s_1})tr(A_{21}A_{22}...A_{2s_2})...tr(A_{L1}A_{L2}...A_{Ls_L})]| \leq K \cdot C(S) \cdot n^{L}
\end{equation}
where \(K=\max_{1 \leq i \leq p,1 \leq j \leq n}{\mathbb{E}[X_{ij}^{2S}]},\) \(S=s_1+...+s_L,\) and \(C(S) \in (0,\infty).\)
\end{proposition}

In particular, Proposition~\ref{proptr} yields each summand in (\ref{relab}) is bounded as
\begin{equation}\label{bdcontr}\tag{\(BC\)}
    |\frac{1}{n}\mathbb{E}[tr(A_{i_1,o}A_{i_2,o}...A_{i_k,o})]| \leq \sqrt{\frac{1}{n^2}\mathbb{E}[tr(A_{i_1,o}A_{i_2,o}...A_{i_k,o})tr(A_{i_1,o}A_{i_2,o}...A_{i_k,o})]} \leq C(k).
\end{equation}
%Subsection~\ref{proptrsect} contains the proof of (\ref{eqtr}) and 
The remainder of this subsection consists of completing the justification of (\ref{relab}) (contingent on (\ref{eqtr})).
\vspace{0.2cm}
\par
Consider the sum in (\ref{relab}): for a tuple \((i_1,i_2,\hspace{0.05cm}...\hspace{0.05cm},i_k) \in \{1,2,\hspace{0.05cm}...\hspace{0.05cm},m\}^k,\) let \(q_1,q_2,\hspace{0.05cm}...\hspace{0.05cm},q_l\) be given by
\[q_1<q_2<...<q_l, \hspace{0.5cm} \{q_1,q_2,\hspace{0.05cm}...\hspace{0.05cm},q_l\}=\{i_s, 1 \leq s \leq k\},\]
and \(m_j=|\{y: 1 \leq y \leq k, i_y=q_j\}|\) \((1 \leq j \leq l).\) The summands with \(\min_{1 \leq j \leq l}{m_j}=1\) make no contribution by linearity of expectation, independence, and \(\mathbb{E}[(A_{s,o})_{l_1l_2}]=0\) for \(1 \leq l_1,l_2 \leq n.\) The remaining terms have \(\min_{1 \leq j \leq l}{m_j} \geq 2,\) and there are at most 
\[\sum_{1 \leq l \leq (k-1)/2}{m^l \cdot l \cdot |\{(x_1,x_2,\hspace{0.05cm}...\hspace{0.05cm},x_l) \in \mathbb{Z}^l_{\geq 0}: x_1+...+x_l=k-2l-1\}|} \leq m^{(k-1)/2} \cdot C(k)\]
summands with \(\max_{1 \leq j \leq l}{m_j} \geq 3\) (the factor \(l\) accounts for choosing the position of the maximum), yielding together with (\ref{bdcontr}) that their contribution to (\ref{relab}) is at most 
\[m^{-k/2} \cdot m^{(k-1)/2} \cdot C(k)=m^{-1/2} \cdot C(k),\]
which is negligible (\(m \to \infty,\) \(k\) is fixed, and \(C(k)<\infty\)). 
\par
It remains to consider the tuples with \(\min_{1 \leq j \leq l}{m_j}=\max_{1 \leq j \leq l}{m_j}=2.\) In particular, (\ref{relab}) ensues when \(2|k+1,\) and solely the case \(2|k\) remains to be treated. Similarly to the proof of the free central limit theorem in Nica and Speicher~\cite{nicasp}, consider the partition in pairs of \(\{1,2,\hspace{0.05cm}...\hspace{0.05cm},k\}\) induced by the corresponding factors in such tuples, i.e., 
\[\{1,2,\hspace{0.05cm}...\hspace{0.05cm},k\}=\cup_{1 \leq r \leq k/2}{\{u_{2r-1},u_{2r}\}}, \hspace{0.5cm} i_{u_{2r-1}}=i_{u_{2r}}=q_r \hspace{0.4cm} (1 \leq r \leq k/2).\]
It is shown next that each noncrossing partition contributes \(1+o(1),\) whereas a crossing partition contributes \(o(1)\) (a partition \((P_v)_{1 \leq v \leq s}\) is called \textit{noncrossing} if there exist no \(a<b<c<d\) with \(a,c \in P_{v_1},b,d \in P_{v_2},\) \(v_1 \neq v_2\)). This will conclude (\ref{relab}): there are at most \(m^{k/2 \cdot }C(k)\) tuples with \(m_1=...=m_{k/2}=~2,\) entailing crossing partitions make a negligible contribution to (\ref{relab}), while the number of tuples corresponding to noncrossing partitions is \(m^{k/2}C_{k/2}(1+o(1))\) because there are \(C_{k/2}\) noncrossing partitions of \(\{1,2,\hspace{0.05cm}...\hspace{0.05cm},k\}\) into pairs\footnote{This claim ensues by showing that \(a_l,\) the number of such partitions of \(\{1,2,\hspace{0.05cm}...\hspace{0.05cm},2l\},\) satisfies the same recurrence as the Catalan numbers do, \(a_l=\sum_{0 \leq j \leq l-1}{a_{j}a_{l-1-j}}\) as \(a_0=a_1=1:\) see Lemma \(8.9\) in Nica and Speicher~\cite{nicasp}.}, and each such partition corresponds to \(m(m-1)...(m-k/2+1)=m^{k/2}(1+o(1))\) tuples \((i_1,i_2,\hspace{0.05cm}...\hspace{0.05cm},i_k) \in \{1,2,\hspace{0.05cm}...\hspace{0.05cm},m\}^k.\) 
\vspace{0.2cm}
\par
\underline{Noncrossing partitions.} Showing
\begin{equation}\label{eqa1}
    \frac{1}{n}\mathbb{E}[tr(A_{1,o}^2A_{i_2,o}...A_{i_{s},o})]=(1+o(1))\frac{1}{n}\mathbb{E}[tr(A_{i_2,o}...A_{i_{s},o})]
\end{equation}
for \(s \in \mathbb{N}, i_2,\hspace{0.05cm}...\hspace{0.05cm},i_s \geq 2\) suffices to conclude that
\[\frac{1}{n}\mathbb{E}[tr(A_{i_1,o}A_{i_2,o}...A_{i_{k},o})]=1+o(1)\]
when the partition corresponding to \((i_1,i_2,\hspace{0.05cm}...\hspace{0.05cm},i_k)\) described above is noncrossing. 
\par
The sufficiency is justified by induction on \(k \in \{2h, h \in \mathbb{N}\}:\) the base case \(k=2\) follows from 
\[\frac{1}{n}\mathbb{E}[tr(A_{1,o}^2)]=\frac{1}{n}\sum_{1 \leq i \leq n}{\mathbb{E}[(A_{1,o}^2)_{ii}]}=1-1/n\]
insofar as
\begin{equation}\label{diaggterms}
    \mathbb{E}[(A^2_{1,o})_{ii}]=\frac{1}{qn}{\sum_{1 \leq j \leq n, j \neq i}{\mathbb{E}[(\sum_{1 \leq l \leq q}{X_{li}X_{lj}})^2]}}=\frac{1}{qn}{\sum_{1 \leq j \leq n,j \neq i}{q}}=1-1/n.
\end{equation}
Take next \(k \geq 4,\) and let \(\{l_1,l_2\}\) a pair in the partition with \(l_2-l_1>0\) minimal. Then \(l_2-l_1=1:\) \(l \in (l_1,l_2)\) cannot be in a pair with any \(l' \not \in (l_1,l_2)\) as the pairs \((l_1,l_2),(l,l')\) would make the partition crossing; hence all the integers in \((l_1,l_2)\) are paired among themselves, and so \((l_1,l_2) \cap \mathbb{N}=\emptyset\) given the minimality underlying \(\{l_1,l_2\}.\) Lastly, \(tr(AB)=tr(BA),\) (\ref{eqa1}), and the induction hypothesis conclude the induction step (the remaining pairs form a noncrossing partition of \(\{1,2,\hspace{0.05cm}...\hspace{0.05cm},l_1-1,l_1+2,\hspace{0.05cm}...\hspace{0.05cm},k-1,k\},\) which can be replaced by \(\{1,2,\hspace{0.05cm}...\hspace{0.05cm},k-2\}\) upon relabeling).
\par
Consider now (\ref{eqa1}): let \(B=A_{i_2,o}...A_{i_{s},o}.\) Since \(A_{1,o}\) and \(B\) are independent, it follows that
\[\frac{1}{n}\mathbb{E}[tr(A_{1,o}^2B)]=\frac{1}{n}\sum_{1 \leq i,j \leq n}{\mathbb{E}[(A_{1,o}^2)_{ij}] \cdot \mathbb{E}[B_{ji}]}=\frac{1}{n}\sum_{1 \leq i \leq n}{\mathbb{E}[(A_{1,o}^2)_{ii}] \cdot \mathbb{E}[B_{ii}]}=(1-1/n)\frac{1}{n}\mathbb{E}[tr(B)]:\]
the last equality is a consequence of (\ref{diaggterms}) and the second to last is yielded by
\begin{equation}\label{vanish}
    \mathbb{E}[(A_{1,o})_{ij}(A_{1,o})_{lr}]=0
\end{equation}
when \(i,j\) and \(l,r\) are not equal as multisets because it gives that for \(i' \ne j',\)
\[\mathbb{E}[(A_{1,o}^2)_{i'j'}]=\sum_{1 \leq k \leq n}{\mathbb{E}[(A_{1,o})_{i'k}(A_{1,o})_{kj'}]}=0.\]
Regarding (\ref{vanish}), assume \(i \ne j, l \ne r\) (else, there is nothing to prove). The claim is clear when \(l \ne i, l \ne j\) (all the products will have exactly one element of the form \(X_{*l},\) which is independent of the rest), and symmetry subsequently entails that \(\{i,j\}=\{l,r\}\) (suppose without loss of generality that \(l=i\) and the expectation does not vanish; then \(j=r\) since \(j=l\) or \(j=r\)). %else, \(i=j,\) and so \(r=i\) as \(r=i\) or \(r=j\)).
\vspace{0.2cm}
\par
\underline{Crossing partitions.} The desired conclusion
\begin{equation}\label{wantedd}
    \frac{1}{n}\mathbb{E}[tr(A_{i_1,o}A_{i_2,o}...A_{i_{k},o})]=o(1)
\end{equation}
for tuples \((i_1,i_2,\hspace{0.05cm}...\hspace{0.05cm},i_k)\) whose corresponding partitions described above (\ref{eqa1}) are crossing is justified by induction on \(k \in \{2h, h \in \mathbb{N}\}.\)
\par
There is nothing to show for \(k=2\) (there is solely one partition and it is noncrossing), and consider next \(k \geq 4.\) If \(i_1=i_2,\) then (\ref{eqa1}) and the induction hypothesis yield (\ref{wantedd}) (the partition in pairs inherited by \(\{3,4,\hspace{0.05cm}...\hspace{0.05cm},k\}\) is also crossing). Suppose next \(i_1=i_s\) with \(s>2:\) then
\[\frac{1}{n}\mathbb{E}[tr(A_{i_1,o}A_{i_2,o}...A_{i_{k},o})]=\frac{1}{n}\mathbb{E}[tr(A_{i_1,o}\overline{A}A_{i_1,o}\overline{B})]\]
with \(\overline{A},\overline{B}\) independent of \(A=A_{i_1,o}.\) Thus,
\[\frac{1}{n}\mathbb{E}[tr(A_{i_1,o}\overline{A}A_{i_1,o}\overline{B})]=\frac{1}{n}\sum_{i,j,l,r}{\mathbb{E}[A_{ij}\overline{A}_{jl}A_{lr}\overline{B}_{ri}]}=\frac{1}{n}\sum_{i,j,l,r}{\mathbb{E}[A_{ij}A_{lr}] \cdot \mathbb{E}[\overline{A}_{jl}\overline{B}_{ri}]}.\]
By virtue of (\ref{vanish}) (which holds for \(A\) as well), the expectation above is
\[\frac{1}{n}\sum_{i\ne j}{\mathbb{E}[A^2_{ij}] \cdot \mathbb{E}[\overline{A}_{ji}\overline{B}_{ji}]}+\frac{1}{n}\sum_{i\ne j}{\mathbb{E}[A^2_{ij}] \cdot \mathbb{E}[\overline{A}_{jj}\overline{B}_{ii}]}+\frac{1}{n}\sum_{i}{\mathbb{E}[A^2_{ii}] \cdot \mathbb{E}[\overline{A}_{ii}\overline{B}_{ii}]}=\frac{1}{n^2}\sum_{i\ne j}{\mathbb{E}[\overline{A}_{ji}\overline{B}_{ji}]}+\frac{1}{n^2}\sum_{i\ne j}{\mathbb{E}[\overline{A}_{ii}\overline{B}_{jj}]}\]
insofar as
\begin{equation}\label{expsq}
    A_{ii}=0, \hspace{0.5cm} \mathbb{E}[A^2_{ij}]=\frac{1}{qn}\mathbb{E}[(\sum_{(i_1-1)q< l\leq i_1q}{X_{li}X_{lj}})^2]=\frac{1}{qn} \cdot q=\frac{1}{n} \hspace{0.5cm} (i \ne j).
\end{equation}
This amounts to
\[\frac{1}{n}\mathbb{E}[tr(A_{i_1,o}A_{i_2,o}...A_{i_{k},o})]=O(\frac{1}{n^2}|\mathbb{E}[tr(\overline{A}\overline{B})]|+\frac{1}{n^2}|\mathbb{E}[tr(\overline{A})tr(\overline{B})]|+\frac{1}{n^2}|\sum_{i}{\mathbb{E}[\overline{A}_{ii}\overline{B}_{ii}]}|):=O(I+II+III).\]
The desired bound (\ref{wantedd}) ensues from (\ref{bdi}), (\ref{specialcase2}), (\ref{specialcase}) below.
\par
(\ref{bdcontr}) gives
\begin{equation}\label{bdi}\tag{\(b1\)}
    I=\frac{1}{n^2}|\mathbb{E}[tr(\overline{A}\overline{B})]| \leq \frac{C(k)}{n}
\end{equation}
(\(k>2\) entails \(\overline{A}\overline{B}\) is a nonempty product), while Proposition~\ref{proptr} gives\footnote{Because \(s \geq 3,\) neither \(\overline{A}\) not \(\overline{B}\) is a trivial/void product: \(\overline{A}=A_{i_2,o}...A_{i_{s-1},o}\) and \(\overline{B}\) shares a factor \(A_{i,o}\) with \(\overline{A}\) since otherwise the partition would be noncrossing.} %\textcolor{red}{double check this}
\[\sum_{i}{\mathbb{E}[(\overline{A}_{ii})^2]} \leq \mathbb{E}[tr(\overline{A}^2)] \leq C(k) \cdot n, \hspace{0.5cm} \sum_{i}{\mathbb{E}[(\overline{B}_{ii})^2]} \leq \mathbb{E}[tr(\overline{B}^2)] \leq C(k) \cdot n,\]
%\textcolor{orange}{(the two cycles can be merged before the edge reductions as they share a vertex \(i,\) leading to the replacement of \(n^2\) by \(n\))}, 
from which
\begin{equation}\label{specialcase}\tag{\(b3\)}
    III=\frac{1}{n^2}|\sum_{i}{\mathbb{E}[\overline{A}_{ii}\overline{B}_{ii}]}| \leq \frac{1}{2n^2}\sum_{i}{\mathbb{E}[(\overline{A}_{ii})^2+(\overline{B}_{ii})^2]} \leq \frac{C(k)}{n}.
\end{equation}
\par
Consider now \(II:\) since the partition corresponding to \((i_1,i_2,\hspace{0.05cm}...\hspace{0.05cm},i_k)\) is crossing, \(\overline{A}\) and \(\overline{B}\) share a matrix \(D=A_{i_l,o}.\) The identity \(tr(BDC)=tr(DCB)\) for \(B,D,C \in \mathbb{R}^{n \times n}\) implies that assuming \(\overline{A}=D\hat{B},\overline{B}=D\hat{C}\) does not restrict generality. Then
\[\frac{1}{n^2}\mathbb{E}[tr(\overline{A})tr(\overline{B})]=\frac{1}{n^2}\mathbb{E}[tr(D\hat{B})tr(D\hat{C})]=\frac{1}{n^2}\sum_{i,j}{\mathbb{E}[(\sum_{l_1}{D_{il_1}\hat{B}_{l_1i}})(\sum_{l_2}{D_{jl_2}\hat{C}_{l_2j}})]}.\]
Property (\ref{vanish}) holds for the entries of \(D,\) which together with \(\hat{B},\hat{C}\) being independent of \(D\) yields that
\[\frac{1}{n^2}\mathbb{E}[tr(\overline{A})tr(\overline{B})]=\frac{1}{n^2}\sum_{i,j,l_1,l_2}{\mathbb{E}[D_{il_1}D_{jl_2}] \cdot \mathbb{E}[\hat{B}_{l_1i}\hat{C}_{l_2j}]}=\]
\begin{equation}\label{lasstt}
   =\frac{1}{n^2}\sum_{i \ne j}{\mathbb{E}[D_{ij}^2] \cdot \mathbb{E}[\hat{B}_{ji}\hat{C}_{ij}]}+\frac{1}{n^2}\sum_{i,l}{\mathbb{E}[D_{il}^2] \cdot \mathbb{E}[\hat{B}_{li}\hat{C}_{li}]}=\frac{1}{n^3}\sum_{i \ne j}{\mathbb{E}[\hat{B}_{ji}\hat{C}_{ij}]}+\frac{1}{n^3}\sum_{i \ne j}{\mathbb{E}[\hat{B}_{ji}(\hat{C}^T)_{ij}]} 
\end{equation}
as \(D_{ii}=0,\mathbb{E}[D_{ij}^2]=\frac{1}{n}\) for \(i \ne j\) (recall (\ref{expsq})). Take now the last two sums in (\ref{lasstt}). If \(\hat{B}=I\) or \(\hat{C}=I,\) then both sums vanish. Else, \(\hat{B},\hat{C}\) are nonempty products of matrices among \((A_{l,o})_{1 \leq l \leq m},\) from which
\[\frac{1}{n^3}|\sum_{i \ne j}{\mathbb{E}[\hat{B}_{ji}\hat{C}_{ij}]}| \leq \frac{1}{n^3} \cdot |\mathbb{E}[tr(\hat{B}\hat{C})]|+\frac{1}{n^3}|\sum_{i}{\mathbb{E}[\hat{B}_{ii}\hat{C}_{ii}]}| \leq \frac{C(k)}{n^2}+\frac{C(k)}{n^2}=\frac{2C(k)}{n^2}\]
in light of (\ref{bdcontr}) and the rationale for (\ref{specialcase}). Furthermore, the same bound holds for the last term in (\ref{lasstt}) because \(\hat{C}^T\) is also a (nonempty) product of matrices among \((A_{l,o})_{1 \leq l \leq m}\) due to \(A_{l,o}^T=A_{l,o},\) amounting to
\begin{equation}\label{specialcase2}\tag{\(b2\)}
    II=\frac{1}{n^2}|\mathbb{E}[tr(\overline{A})tr(\overline{B})]| \leq \frac{4C(k)}{n^2}.
\end{equation}

\subsection{Variance}\label{subsect2}

Consider now (\ref{need2}):
\begin{equation}\label{4mom}
    \mathbb{E}[(\frac{1}{n}tr(\overline{S}_{m,o}^k)-\frac{1}{n}\mathbb{E}[tr(\overline{S}_{m,o}^k)])^2]=m^{-k}\sum_{(i_{jl})_{1 \leq l \leq k, 1 \leq j \leq 2}}{\frac{1}{n^2}\mathbb{E}[\overline{tr}(A_{i_{11},o}...A_{i_{1k},o})\overline{tr}(A_{i_{21},o}...A_{i_{2k},o})]},
\end{equation}
where \(\overline{tr}(A):=tr(A)-\mathbb{E}[tr(A)]\) for a random matrix \(A \in \mathbb{R}^{n \times n}\) whose diagonal entries have finite expectations. Similarly to the treatment of the first moment in the previous subsection, a proposition regarding expectations of such products is crucial. (Once again, the generality of the statement facilitates the use of induction in its proof.)

\begin{proposition}\label{proptr4}
Suppose \((A_{ji})_{1 \leq j \leq L, 1 \leq i \leq s_j} \subset \{A_{1,o},A_{2,o},\hspace{0.05cm}...\hspace{0.05cm},A_{m,o}\}.\) Then for \(0 \leq L_1 \leq L,\)
\begin{equation}\label{eqtr2}
    |\mathbb{E}[\prod_{1 \leq j \leq L_1}{\overline{tr}(A_{j1}A_{j2}...A_{js_j})}\cdot \prod_{L_1<j \leq L}{tr(A_{j1}A_{j2}...A_{js_j})}]| \leq K \cdot C(S) \cdot n^{L-L_1}
\end{equation}
where \(K=\max_{1 \leq i \leq p,1 \leq j \leq n}{\mathbb{E}[X_{ij}^{2S}]},\) \(S=s_1+...+s_L,\) and \(C(S) \in (0,\infty).\)
\end{proposition}

The special case \(L_1=L=2\) yields all terms in (\ref{4mom}) are \(O(n^{-2}):\)
\begin{equation}\label{smll}
    \frac{1}{n^2}|\mathbb{E}[\overline{tr}(A_{i_{11},o}...A_{i_{1k},o})\overline{tr}(A_{i_{21},o}...A_{i_{2k},o})]| \leq \frac{C(k)}{n^2}.
\end{equation}
%Proposition~\ref{proptr4} is justified in section~\ref{sect3}, and 
The remainder of this subsection consists of the proof of (\ref{need2}) conditional on (\ref{eqtr2}). %the above result.
\vspace{0.2cm}
\par
Consider the sum in (\ref{4mom}): the nontrivial contributions come from tuples in which each underlying matrix has multiplicity at least \(2\) (else, linearity of expectation, independence, and \(\mathbb{E}[(A_{i,o})_{l_1l_2}]=0\) for \(1 \leq l_1,l_2 \leq n\) entail the expectation vanishes): in such cases, 
\[|\{i_{jl}, 1 \leq l \leq k, 1 \leq j \leq 2\}| \leq k,\] 
from which there are at most \(m^{k}\cdot C(k)\) tuples of this form. Lastly, (\ref{smll}) renders each tuple contributes at most \(\frac{C(k)}{n^2},\) whereby the desired claim ensues:
\[\mathbb{E}[(\frac{1}{n}tr(\overline{S}_{m,o}^k)-\frac{1}{n}\mathbb{E}[tr(\overline{S}_{m,o}^k)])^2] \leq \frac{C(k)}{n^2}.\]

%\color{purple}
\section{Expectations of Products}\label{sect3}

This section consists of the proofs %of two particular cases 
of Propositions~\ref{proptr} and \ref{proptr4}, the key results in the proof of Theorem~\ref{th1}, under an additional assumption on the entries of \(X,\)
\begin{equation}\label{sym}\tag{SYM}
     X_{ij} \overset{d}{=} -X_{ij} \hspace{0.5cm} (1 \leq i \leq p, \hspace{0.05cm} 1 \leq j \leq n).
\end{equation}
%The reason for introducing this assumption is twofold: it makes the argument flow, it separates 
In the expectations treated in these propositions, there are two driving forces behind the leading terms, the structure of the graph naturally associated with each summand and the expectation of its corresponding random variable. The symmetry assumption (\ref{sym}) separates the two: the latter becomes somewhat straightforward to track, reducing the question of interest to understanding the former. The relation between these two components is reverted in section~\ref{removesym} which dispenses with (\ref{sym}) by introducing a new sublinear operator on polynomial rings, \(\mathbb{E}_+,\) meant to replace a certain monotonicity property engendered by the symmetry assumption, a property that is a direct consequence of %\textcolor{red}{double check: 1 operator?}
\[\mathbb{E}[\prod_{1 \leq i \leq p, 1 \leq j \leq n}{X_{ij}^{m_{ij}}}] \geq 0\]  
for all \((m_{ij})_{1 \leq i \leq p, 1 \leq j \leq n} \subset \mathbb{Z}_{\geq 0}.\)
\par
The remainder of the section is organized as follows. Subsection
\begin{itemize}
    \item \ref{proptrsect} presents the proof of Proposition~\ref{proptr} under (\ref{sym}),
    \item \ref{proptrsect4} consists of the proof of Lemma~\ref{lemmaprod}, a fundamental result for the argument in subsection~\ref{proptrsect}, %and
    \item \ref{prodmt} contains the proof of Proposition~\ref{proptr4} under (\ref{sym}).
\end{itemize}

\subsection{Products of Traces}\label{proptrsect}

The objective of this subsection is Proposition~\ref{proptr} under the additional assumption (\ref{sym}): the argument relies on Lemma~\ref{lemmaprod}, whose proof is contained in the next subsection.
%\textcolor{green}{\textbf{HERE}}

\begin{proof}[Proof of Proposition~\ref{proptr} under (\ref{sym})]
Suppose (\ref{sym}) holds: all constants below will depend implicitly on the moments of \((X_{ij}),\) a dependence that is dropped for the sake of simplicity insofar as it can be easily seen that their contribution is at most a factor of
\[\max_{(q_j)_{1 \leq j \leq s}\subset \mathbb{Z}_{\geq 0}: q_1+...+q_{s}=2S}{\prod_{1 \leq r \leq s}{\mathbb{E}[X_{i_rj_r}^{q_{r}}]}}=\max_{1 \leq r \leq s}{\mathbb{E}[X_{i_rj_r}^{2S}]} \leq K,\]
the equality being a consequence of Lyapunov's inequality
%which equals \(K\) 
(the bound is preserved by the induction employed later on due to this very inequality). Furthermore, notice that the absolute value for the expectation of interest can be dropped (a direct consequence of independence, (\ref{sym}), and linearity of expectation), and assume without loss of generality that \(n \geq 3\) (\(n \leq 2\) is immediate).
\par
If all matrices \((A_{ji})_{1 \leq j \leq L, 1 \leq i \leq s_j}\) are equal, then for \((i_1,i_2,\hspace{0.05cm}...\hspace{0.05cm}, i_L) \in \{1,2,\hspace{0.05cm}...\hspace{0.05cm}n\}^L\) fixed, Lemma~\ref{lemmaprod} yields
\begin{equation}\label{diagterms}
    \mathbb{E}[\prod_{1 \leq h \leq L}(D^{s_{h}})_{i_{h}i_{h}}] \leq C(s_1+...+s_Q) \cdot n^{Q_0-Q_0}=C(S)
\end{equation}
where \(D=A_{11},Q_0=|\{i_h, 1 \leq h \leq L\}|\) (the loops \((i_hi_h)_{1 \leq h \leq L}\) can be arranged into \(Q_0\) cycles), whereby the result ensues due to
\[\mathbb{E}[tr(A_{11}A_{12}...A_{1s_1})tr(A_{21}A_{22}...A_{2s_2})...tr(A_{L1}A_{L2}...A_{Ls_L})]=\sum_{(i_1,i_2,\hspace{0.05cm}...\hspace{0.05cm},i_L)}{\mathbb{E}[\prod_{1 \leq h \leq L}(D^{s_{h}})_{i_{h}i_{h}}]}\]
(there are \(n^L\) summands, and each contributes at most \(C(S)\)).
Else, let \(D \in \{A_{ji},1 \leq j \leq L, 1 \leq i \leq s_j\}\)\footnote{\(D\) is subsequently chosen to satisfy a maximality condition.}, and assume its multiplicity in the multiset \((A_{ji})_{1 \leq j \leq L, 1 \leq i \leq s_j}\) is least \(2:\) otherwise the expectation vanishes by linearity of expectation, independence, and \(\mathbb{E}[D_{ij}]=0\) for \(1 \leq i,j \leq n.\) %Since \(tr(AB)=tr(BA),\) suppose without loss of generality that 
Because
\begin{equation}\label{clusterd}
    tr(A_{j1}A_{j2}...A_{js_j})=tr(M_{j0}D^{\beta_{j1}}M_{j1}D^{\beta_{j2}}M_{j2}...D^{\beta_{jt_j}}M_{jt_j}) \hspace{0.5cm} (1 \leq j \leq L)
\end{equation}
for \((\beta_{jr}) \subset \mathbb{Z}_{\geq 0},(\beta_{jr})_{r>1} \subset \mathbb{N},\) and \((M_{jr})\) independent of \(D,\) the expectation of interest can be written as
\begin{equation}\label{finalexp}
    \sum_{(i_l)_{l \leq 2T}}{\mathbb{E}[(D^{
    \alpha_1
    })_{i_1i_2}(D^{\alpha_2})_{i_3i_4}...(D^{\alpha_T})_{i_{2T-1}i_{2T}}] \cdot \mathbb{E}[(P_1)_{i_0i_1}(P_2)_{i_2i_3}...(P_T)_{i_{2T}i_{2T-2t_j}}]}
\end{equation}
for some \(T \in \mathbb{N},\) \((\alpha_i)_{1 \leq i \leq T} \subset \mathbb{Z}_{\geq 0},\sum_{i \leq T}{\alpha_i} \geq 2,\) and \((P_i)_{1 \leq i \leq T}\) products of the form \(A_{j_1,o}A_{j_2,o}...A_{j_s,o}, s \geq 0\) that are thus independent of \(D.\)
\par
It suffices to consider solely the case in which all elements of the multiset \((i_j)_{1 \leq j \leq 2T}\) have even multiplicity: to see this, suppose \(i_l\) has odd multiplicity. If there exists \(1 \leq j \leq T\) with \(\alpha_j=1,i_{2j-1}=i_{2j},\) then 
\begin{equation}\label{dexp}
    \mathbb{E}[(D^{
    \alpha_1
    })_{i_1i_2}(D^{\alpha_2})_{i_3i_4}...(D^{\alpha_T})_{i_{2T-1}i_{2T}}]=0;
\end{equation}
else, each of the \(T\) factors in (\ref{dexp}) can be decomposed as a sum of products of entries of \(X\) (see (\ref{formpow})), a decomposition which extends to the product of interest, and in each summand, there will be an odd number of entries (including multiplicities) among \((X_{si_l})_{1 \leq s \leq mq},\) rendering (\ref{dexp}) (via symmetry and independence). When the aforesaid condition on \((i_j)_{1 \leq j \leq 2T}\) holds, these \(2T\) indices can be arranged into pairs of equal values, and the undirected edges \((i_{2j-1}i_{2j})_{1 \leq j \leq T}\) can be split into a union of cycles. To justify the latter claim, begin with \((i_{2j-1}i_{2j})_{1 \leq j \leq T},\) seen as (undirected) paths, and iterate the following procedure. Choose \(\mathbf{p}_1,\mathbf{p}_2\) arbitrarily among the existing paths, and glue them into one path if \(\mathbf{p}_1,\mathbf{p}_2\) share an endpoint (using this shared vertex), or \(\mathbf{p}_1\) has equal endpoints and shares some vertex with \(\mathbf{p}_2\) (attach \(\mathbf{p}_1\) at a shared vertex). Since the number of paths does not increase and each gluing reduces it by \(1,\) after finitely many steps, there is no possible gluing left: this entails all resulting paths are cycles because otherwise there exists one with endpoints \(u \ne v,\) and hence \(u\) (as well as \(v\)) has odd multiplicity in the original multiset, absurd (each time \(u\) is an interior vertex\footnote{For a path \((v_0,v_1,\hspace{0.05cm}...\hspace{0.05cm},v_m),\) call \((v_j)_{0<j<m}\) interior vertices.} of a path corresponds to two copies of it in the multiset, and \(u\) is an endpoint of a path solely once: otherwise another gluing is possible). %this completes the proof of the claim. 
\par
Take next such a decomposition in cycles, %with their number \(Q,\) %\textcolor{blue}{minimal}, 
and denote by \((L_h)_{1 \leq h \leq Q}\) their lengths. Assume also that \(\max_{1 \leq h \leq Q}{L_h}\) is maximal among all choices of \(D,\) and proceed by induction on
\[\gamma=\sum_{1 \leq h \leq Q}{L_h}+\sum_{1 \leq h \leq Q, 1 \leq j \leq L_h}{\alpha_{hj}} \geq 2\]
(keeping the notation in Lemma~\ref{lemmaprod}: that is, the \(h^{th}\) cycle is \((i_{h1},i_{h2},\hspace{0.05cm}...\hspace{0.05cm},i_{hL_h},i_{h1})\) with corresponding exponents \((\alpha_{hj})_{1 \leq j \leq L_h}\)). The base case \(\gamma=2\) corresponds to \(Q=1,L_1=1,\alpha_{11}=1,\) and it is clear as \(\mathbb{E}[D_{ij}]=0\) for \(1 \leq i,j \leq n.\) Suppose next \(\gamma \geq 3:\) analyze separately \(\max_{1 \leq h \leq Q}{L_h}=1,\) and \(\max_{1 \leq h \leq Q}{L_h}\geq 2.\)
\vspace{0.2cm}
\par
\textbf{Case \(1:\)} \(\max_{1 \leq h \leq Q}{L_h}=1.\)
\par
Because \(\max_{1 \leq h \leq Q}{L_h}\) is maximal over \(D \in \{A_{ji},1 \leq j \leq L, 1 \leq i \leq s_j\},\) it follows that this maximum is \(1\) for all elements of this set. Hence the contribution of each of the \(L\) products depends solely on one entry: that is, if a product equals \(D_1^{\kappa_1}D_2^{\kappa_2}...D_m^{\kappa_m}\) with \(D_i \neq D_{i+1}\) for \(1 \leq i \leq m-1\) and \(\kappa_1,\kappa_2,\hspace{0.05cm}...\hspace{0.05cm},\kappa_m \in \mathbb{N},\) then its contribution to the expectation of interest is %via its trace is
\[\sum_{1 \leq i \leq n}{(D_1^{\kappa_1})_{ii}(D_2^{\kappa_2})_{ii}...(D_m^{\kappa_m})_{ii}}\]
(otherwise there will be a cycle of length at least \(2\) among the ones previously described). Independence and (\ref{diagterms}) rewritten as
\[\mathbb{E}[(D^{
    \alpha_1
    })_{r_1r_1}(D^{\alpha_2})_{r_2r_2}...(D^{\alpha_T})_{r_{T}r_{T}}] \leq C(\alpha_1+...+\alpha_T)\]
yield the claimed bound (there are \(n^L\) possibilities for the indices parametrizing the contributions of the \(L\) factors, and each fixed tuple makes a contribution of size at most \(C(S)\)).

\vspace{0.2cm}
\par
\textbf{Case \(2:\)} \(\max_{1 \leq h \leq Q}{L_h} \geq 2.\)
\par
Take a cycle \((j_1,j_2,\hspace{0.05cm}...\hspace{0.05cm},j_{L_0},j_1)\) among the ones described above with \(L_0 \geq 2,\) and for ease of notation, let \((\kappa_s)_{1 \leq s \leq L_0}\) be the coefficients associated with the edges \((j_sj_{s+1})_{1 \leq s \leq L_0},\) where \(j_{L_0+1}:=j_1.\) Suppose without loss of generality that \(j_2\) has the largest multiplicity in the multiset \(j_1,j_2,\hspace{0.05cm}...\hspace{0.05cm},j_{L_0}\) (label the vertices of the cycle to guarantee this). There are three possibilities depending on the order in which \(D^{\kappa_1},D^{\kappa_2}\) appear in their respective products, and whether these products (among the original \(L\) factors in (\ref{eqtr})) are the same or not. %When \(D^{\kappa_1},D^{\kappa_2}\) appear in the same product, it will be assumed without loss of generality that \(D^{\kappa_1}\) precedes \(D^{\kappa_2}\) since the cycles considered being undirected make the two possibilities symmetric (i.e., the cycle can be rewritten as \((j_3,j_2,j_1,j_{L_0},\hspace{0.05cm}...\hspace{0.05cm},j_{5},j_4,j_3),\) %\((j_{L_0},j_{L_0-1},\hspace{0.05cm}...\hspace{0.05cm},j_{2},j_1),\) 
%and the property defining \(j_2\) continues to hold). 
In all three situations below, it is described how a term underlying the expectation of interest can be mapped to another term in a similar expectation but with the corresponding \(\gamma\) smaller. Despite this mapping %underlying the reduction in \(\gamma\) that takes trace terms to other trace terms is 
not being injective, the preimage of each element in the range has size bounded in \(\alpha,\) and this property together with all such expectations being nonnegative entails that the lack of injectivity is not an issue (due to the claimed bound in the proposition tracking closely solely the exponent of \(n\)). Furthermore, %these considerations and 
\(tr(AB)=tr(BA)\) %and the symmetry between \(i_1,i_3\) 
allows to assume \((D^{\kappa_1})_{j_1j_2}\) appears (instead of \((D^{\kappa_1})_{j_2j_1}\)) in these decompositions, and when both clusters appear in the same product, the symmetry between \(j_1,j_3,\) alongside \(tr(AB)=tr(BA)\) permits assuming \((D^{\kappa_1})_{j_1j_2}\) precedes the contribution of \(D^{\kappa_2},\) \((D^{\kappa_1})_{j_2j_3}\) or \((D^{\kappa_1})_{j_3j_2}\) \(-\) this explains why considering only the three cases below suffices.
\par
\((a)\) The two products have identical indices, and the order in which they appear is 
\[(M_0)_{j_0j_1}(D^{\kappa_1})_{j_1j_2}(M_1)_{j_2j_3}(D^{\kappa_2})_{j_3j_2}(M_2)_{j_2j_0}:\] 
then \(j_2\) can be dropped from the cycle because \(D\) being symmetric gives
\[(M_0)_{j_0j_1}(D^{\kappa_1})_{j_1j_2}(M_1)_{j_2j_3}(D^{\kappa_2})_{j_3j_2}(M_2)_{j_2j_0}=(D^{\kappa_1})_{j_1j_2}(D^{\kappa_2})_{j_2j_3} \cdot (M_1^T)_{j_3j_2}(M_2)_{j_2j_0}(M_0)_{j_0j_1},\]
which in turn entails that in expectation, summing over \(j_2\) yields at most \((D^{\kappa_1+\kappa_2})_{j_1j_3}(M_1^TM_2M_0)_{j_3j_1}.\) This reduces \(\gamma\) without changing the number of products (\(L_0 \geq 2\)), and thus the induction hypothesis can be used.
%This will reduce \(\gamma\) without changing the number of products (\(L_0 \geq 2\)), and thus the induction hypothesis can be used.
\par
\((b)\) The two products have different indices: similarly to case \((a),\) the index \(j_2\) can be dropped from the cycle and the two products can be merged into one as their contributions are
\[(M_1)_{j_0j_1}(D^{\kappa_1})_{j_1j_2}(M_2)_{j_2j_0}, \hspace{0.5cm} (M_3)_{j'_{0}j_2}(D^{\kappa_2})_{j_2j_3}(M_4)_{j_3j'_0},\]
which can be rearranged as
\[(D^{\kappa_1})_{j_1j_2}(D^{\kappa_2})_{j_2j_3} \cdot (M_4)_{j_3j'_0}(M_3)_{j'_{0}j_2}(M_2)_{j_2j_0}(M_1)_{j_0j_1}\]
(hence the two products can be replaced by one, \(D^{\kappa_1+\kappa_2}M_4M_3M_2M_1).\)
This reduces \(\gamma\) by \(1\) because \(L_0\) shrinks by \(1,\) and the induction hypothesis can be used.
\par
\((c)\) The two products have identical indices, and the order in which the powers appear is
\[(M_0)_{j_0j_1}(D^{\kappa_1})_{j_1j_2}(M_1)_{j_2j_2}(D^{\kappa_2})_{j_2j_3}(M_2)_{j_3j_0}.\]
If \(j_l=j_2\) for some \(l \ne 2,\) then \((M_1)_{j_2j_2}\) can be attached to another product, and the cycle can be reduced again by replacing the product above with \(D^{\kappa_2+\kappa_1}M_0^TM_2^T\) from 
\[(M_0)_{j_0j_1}(D^{\kappa_1})_{j_1j_2}(M_1)_{j_2j_2}(D^{\kappa_2})_{j_2j_3}(M_2)_{j_3j_0}=(M_1)_{j_2j_2}(D^{\kappa_2})_{j_3j_2}(D^{\kappa_1})_{j_2j_1}(M_0^T)_{j_1j_0}(M_2^T)_{j_0j_3}\]
(then \(\gamma\) decreases by \(1\) as \(L_0\) drops by \(1\)). Else, \(j_2\) does not appear among \(j_1,j_3,\hspace{0.05cm}...\hspace{0.05cm},j_{L_0},\) and given its defining property, it follows that \((j_k)_{1 \leq k \leq L_0}\) are pairwise distinct. Furthermore, all \(Q\) cycles will have pairwise distinct vertices (otherwise \((M_1)_{j_2j_2}\) could be attached to another product and the induction hypothesis would lead to the desired bound). Lemma~\ref{lemmaprod} and the remark below it (see (\ref{foo})) give
\[\mathbb{E}[\prod_{1 \leq h \leq Q}{(D^{\alpha_{h1}})_{i_{h1}i_{h2}}(D^{\alpha_{h2}})_{i_{h2}i_{h3}}...(D^{\alpha_{hL_h}})_{i_{hL_h}i_{h1}}}] \leq  n^{-1}C(\alpha-1) \cdot\]
\begin{equation}\label{inn}
    \cdot \mathbb{E}[(D^{\kappa_1+\kappa_2-1})_{j_1j_3}(D^{\kappa_3})_{j_3j_4}...(D^{\kappa_{L_0}})_{j_{L_0}j_1}\mathbb{E}[\prod_{1 \leq h \leq Q,h \neq g}{(D^{\alpha_{h1}})_{i_{h1}i_{h2}}(D^{\alpha_{h2}})_{i_{h2}i_{h3}}...(D^{\alpha_{hL_h}})_{i_{hL_h}i_{h1}}}],
\end{equation}
insofar as both expectations are of order\footnote{Up to positive multiplicative constants in \(\alpha:\) here \(n \geq 3\) is used for the lower bound, namely, \(1-2/n \geq 1/3>0.\)}
\[n^{Q-\sum_{1 \leq h \leq Q}{L_h}},\]
where \((j_1,j_2,\hspace{0.05cm}...\hspace{0.05cm},j_{L_0},j_1)=(i_{g1},i_{g2},\hspace{0.05cm}...\hspace{0.05cm},i_{gL_{g}},i_{g1}).\) 
Finally, by creating a new product\footnote{\(M_1\) is a nonempty product due to the definition of the powers \((D^{\beta_{jr}})\) in (\ref{clusterd}).}, \(M_1,\) and replacing the one above with \(D^{\kappa_1+\kappa_2-1}M_0^TM_2^T,\) the induction hypothesis can be used again (\(\gamma\) shrinks by \(2\) as both \(L_0,\sum_{1 \leq h \leq Q, 1 \leq j \leq L_h}{\alpha_{hj}}\) drop by \(1\)): the exponent of \(n\) in the bound is as claimed due to the increase in \(L\) being counteracted by the saving \(n^{-1}\) in (\ref{inn}). %\textcolor{red}{ALL CYCLES MUST BE INCLUDED DUE TO POTENTIAL DEPENDENCIES, EVERYTHING STILL FINE BECAUSE VERTICES REMAIN PAIRWISE DISTINCT-ELSE THE ATTACH MOVE CAN BE USED}
\vspace{0.1cm}
\par
The proof of the proposition is now complete.%\textcolor{red}{induct on sum of ls-the powers do not matter}
\end{proof}

\subsection{Products of Entries}\label{proptrsect4}

The objective of this subsection is Lemma~\ref{lemmaprod}, a vital tool in the argument of the previous subsection. A few remarks on the expectation in (\ref{entryineqgen}) are in order. The proof of the special case of Proposition~\ref{proptr} in the previous subsection remains valid when the powers \(D^{\alpha_j}\) are replaced by copies of \(D,\) i.e., \(\alpha_j=1\) for all \(j,\) because the cycle reduction, the key in the induction step, is preserved in the latter case as well: however, the proof of the proposition in full generality in subsection~\ref{subsect42} fails to hold when the aforesaid substitution is performed due to the definition of \(\gamma,\) the integer used for induction (see (\ref{gammadef})), which requires handling products of entries of \(D^{\alpha_j}\) with \(\alpha_j \in \mathbb{N}.\)
%the auxiliary matrices \(L\) introduced to guarantee (\ref{disjri}) (products such as the ones appearing below must be treated because.

\begin{lemma}\label{lemmaprod}
For \(D=A_{1,o},Q \in \mathbb{N}, (i_{hj})_{1 \leq h \leq Q, 1 \leq j \leq L_h} \in \{1,2,\hspace{0.05cm}...\hspace{0.05cm},n\},(L_h)_{1 \leq h \leq Q},(\alpha_{hr})_{1 \leq h \leq Q,1 \leq r \leq L_q} \subset \mathbb{N},\) %the following holds
\begin{equation}\label{entryineqgen}
         \mathbb{E}[\prod_{1 \leq h \leq Q}(D^{\alpha_{h1}})_{i_{h1}i_{h2}}(D^{\alpha_{h2}})_{i_{h2}i_{h3}}...(D^{\alpha_{hL_h}})_{i_{hL_h}i_{h1}}] \leq K \cdot C(\alpha) \cdot n^{Q-|\{i_{hj}, 1 \leq h \leq Q, 1 \leq j \leq L_h\}|}
     \end{equation}
so long as (\ref{sym}) holds, %and \((i_{hj})_{1 \leq j \leq L_h}\) are pairwise distinct for all \(1 \leq h \leq Q,\) 
where
\[K=\max_{1 \leq i \leq q,1 \leq j \leq n}{\mathbb{E}[X_{ij}^{2\alpha}]}, \hspace{0.5cm}\alpha=\sum_{1 \leq h \leq Q, 1 \leq j \leq L_h}{\alpha_{hj}}, \hspace{0.5cm} C(\alpha) \in (0,\infty).\]
\end{lemma}

%\textcolor{red}{ADD REMARK ABOUT TIGHTNESS WHEN ALL VERTICES ARE PAIRWISE DISTINCT}

\begin{proof}
    Let \(A=(nq)^{-1/2}\sum_{1 \leq l \leq q}{X_lX_l^T}:\) Lemma~\ref{lemmaprodhelper} gives
    \[\mathbb{E}[\prod_{1 \leq h \leq Q}(A^{\alpha_{h1}})_{i_{h1}i_{h2}}(A^{\alpha_{h2}})_{i_{h2}i_{h3}}...(A^{\alpha_{hL_h}})_{i_{hL_h}i_{h1}}] \leq K \cdot C(\alpha) \cdot n^{Q-|\{i_{hj}, 1 \leq h \leq Q, 1 \leq j \leq L_h\}|},\]
    from which (\ref{entryineqgen}) follows by linearity of expectation, (\ref{sym}), and
    \[\mathbb{E}[A_{i_1i_2}...A_{i_{2T-1}i_{2T}}] \geq \mathbb{E}[D_{i_1i_2}...D_{i_{2T-1}i_{2T}}]\]
    for \((i_j)_{1 \leq j \leq 2T} \subset \{1,2,\hspace{0.05cm}...\hspace{0.05cm},n\}\) (\(A_{ij}=D_{ij}\) when \(i \ne j,\) and \(D_{ii}=0\)).
\end{proof}

\textbf{Remarks:} Inequality (\ref{entryineqgen}) is tight when \((i_{hj})_{1 \leq h \leq Q, 1 \leq j \leq L_h}\) are pairwise distinct in the sense that
\begin{equation}\label{foo}
    \mathbb{E}[\prod_{1 \leq h \leq Q}(D^{\alpha_{h1}})_{i_{h1}i_{h2}}(D^{\alpha_{h2}})_{i_{h2}i_{h3}}...(D^{\alpha_{hL_h}})_{i_{hL_h}i_{h1}}] \geq (1-2/n)^{\alpha-\sum_{1 \leq h \leq Q}{L_h}} \cdot 2^{Q-\alpha/2} \cdot n^{Q-\sum_{1 \leq h \leq Q}{L_h}}.
\end{equation}
See remarks after Lemma~\ref{lemmaprodhelper}, particularly (\ref{lbde}): in this case, an additional constraint is needed, each interior vertex \(r_{hju}\) must also be distinct from its neighbors (to preserve the validity of (\ref{formpow})), entailing there are at least \(n-2\) choices for each of them (by selecting them one at a time).
\vspace{0.2cm}
\par
The remainder of this subsection consists of the proof of Lemma~\ref{lemmaprodhelper}: the reason for replacing \(A_{1,o}\) by its uncentered version \((nq)^{-1/2}\sum_{1 \leq l \leq q}{X_lX_l^T}\) is that the entries of the latter will turn out to be amenable to induction, while the former are not. %(the main reduction relies on replacing \(A_{ij}A_{jl}\) by \((nq)^{-1/2}A_{il}\) in expectations: this induction is the key ingredient in the main argument below

\begin{lemma}\label{lemmaprodhelper}
For \(A=(nq)^{-1/2}\sum_{1 \leq l \leq q}{X_lX_l^T},\) %with \((X_i)_{1 \leq i \leq q} \subset \mathbb{R}^{n}.\) Then %the following holds
\begin{equation}\label{entryineqgenhelp}
         \mathbb{E}[\prod_{1 \leq h \leq Q}(A^{\alpha_{h1}})_{i_{h1}i_{h2}}(A^{\alpha_{h2}})_{i_{h2}i_{h3}}...(A^{\alpha_{hL_h}})_{i_{hL_h}i_{h1}}] \leq K \cdot C(\alpha) \cdot n^{Q-|\{i_{hj}, 1 \leq h \leq Q, 1 \leq j \leq L_h\}|},
     \end{equation}
when \(Q \in \mathbb{N}, (i_{hj})_{1 \leq h \leq Q, 1 \leq j \leq L_h} \in \{1,2,\hspace{0.05cm}...\hspace{0.05cm},n\},(L_h)_{1 \leq h \leq Q},(\alpha_{hr})_{1 \leq h \leq Q,1 \leq r \leq L_q} \subset \mathbb{N},\) so long as (\ref{sym}) holds, %and \((i_{hj})_{1 \leq j \leq L_h}\) are pairwise distinct for all \(1 \leq h \leq Q,\) 
where
\[K=\max_{1 \leq i \leq q,1 \leq j \leq n}{\mathbb{E}[X_{ij}^{2\alpha}]}, \hspace{0.5cm}\alpha=\sum_{1 \leq h \leq Q, 1 \leq j \leq L_h}{\alpha_{hj}}, \hspace{0.5cm} C(\alpha) \in (0,\infty).\]
\end{lemma}

\begin{proof}
    For ease of notation, the dependence on the moments of \((X_{ij}),\) encompassed by \(K,\) is dropped 
    (the argument is idem to the one in the proof of Proposition~\ref{proptr} under (\ref{sym}) in the previous subsection), and solely the dependence on \(\alpha\) and \(n\) is tracked. 
    \par
    Use induction on \(\alpha.\) The base case \(\alpha=1\) is immediate: \(Q=1,L_1=1\) give the bound \(C(1),\) while
    \[\mathbb{E}[A_{ii}]=(nq)^{-1}\mathbb{E}[\sum_{1 \leq s \leq q}{X_{si}^2}]=n^{-1}.\]
    Take next \(\alpha \geq 2,\) and proceed with the induction step.
    \par
    For \(1 \leq h \leq Q, 1 \leq j \leq L_h,\)
      \[(A^{\alpha_{hj}})_{i_{hj}i_{h(j+1)}}=\sum_{(r_{hjt})_{1 \leq t \leq \alpha_{hj}-1}}{A_{i_{hj}r_{hj1}}A_{r_{hj1}r_{hj2}}...A_{r_{hj(\alpha_{hj}-1)}i_{h(j+1)}}}=\]
    %\begin{equation}\label{formpow}
    %    =\sum_{i_{hj} \ne r_{hj1} \neq r_{hj2} \neq ... \neq r_{hj(\alpha_{hj}-1)} \ne i_{h(j+1)},(s_{hjt})_{1 \leq t \leq \alpha_{hj}}}{X_{i_{hj}s_{hj1}}X_{r_{hj1}s_{hj1}}X_{r_{hj1}s_{hj2}}X_{r_{hj2}s_{hj2}}...X_{r_{hj(\alpha_j-1)}s_{hj\alpha_j}}X_{i_{h(j+1)}s_{hj\alpha_j}}}.
    %\end{equation}
\begin{equation}\label{formpow}
    =\sum_{(r_{hju})_{1 \leq u \leq \alpha_{hj}-1},(s_{hjt})_{1 \leq t \leq \alpha_{hj}}}{X_{s_{hj1}i_{hj}}X_{s_{hj1}r_{hj1}}X_{s_{hj2}r_{hj1}}X_{s_{hj2}r_{hj2}}...X_{s_{hj\alpha_j}r_{hj(\alpha_j-1)}}X_{s_{hj\alpha_j}i_{h(j+1)}}}.
\end{equation}
%where \(r_{hj0}:=i_{hj},r_{hj\alpha_{hj}}:=i_{h(j+1)}.\)
This yields that the left-hand side term in (\ref{entryineqgenhelp}) can be written as a sum over \(Q\) (labeled) cycles in which each edge has an integer in \(\{1,2,\hspace{0.05cm}...\hspace{0.05cm},q\}\) associated with it, the \(h^{th}\) cycle %having length \(L_h\) and
being a union of \(L_h\) paths with fixed vertices and lengths (i.e., there is a path from \(i_{hj}\) to \(i_{h(j+1)}\) of length \(\alpha_{hj}\) for \(1 \leq j \leq L_h\) with \(i_{h(L_h+1)}:=i_{h1}\)). It suffices to consider solely the tuples \((r_{hju},s_{hjt})_{h,j,u,t}\) that contribute to (\ref{entryineqgen}) products of even degree monomials in \((X_{ij})_{1 \leq i \leq q,1 \leq j \leq n}\) (the rest have vanishing expectations by symmetry and independence). The copies of each random variable will be paired, and each pair will lead to replacing two edges in a cycle with an edge (or two isolated vertices). %Before proceeding with these reductions, assume that
     %\begin{equation}\label{norfixed}
     %    \{r_{hju},1 \leq h \leq Q, 0<u< \alpha_{hj}\} \cap \{i_{hj}, 1 \leq h \leq Q, 1 \leq j \leq L_h\}=\emptyset:
     %\end{equation}
     %this can be accomplished at a multiplicative cost \(C(\alpha)\) (the vertices \((r_{hju})_{h,j,u}\) that are among the fixed vertices \((i_{hj})_{h,j}\) can be considered fixed: this can solely augment the number of fixed vertices in each cycle, it does not change the exponent of \(n\) in the desired bound and allows assuming (\ref{norfixed})).
     \par
      %Assume without loss of generality that \(L_1=\max_{1 \leq h \leq Q}{L_h},\) and 
      Consider all edges of the \(Q\) cycles that are incident with \(i_{11}\) and have \(s_{111}\) as their associated integer. There are two possibilities depending on whether in the contribution of the tuple \((i)\) all random variables are \(X_{s_{111}i_{11}},\) or \((ii)\) not.
     \par
     \((i)\) Since \(s_{hj1}i_{hj}=s_{111}i_{11},\) it follows that \(i_{hj}=i_{11},s_{hj1}=s_{111}\) for all \(1 \leq h \leq Q, 1 \leq j \leq L_h,\) and similarly, \(r_{hju}=i_{11},s_{hjt}=s_{111}\) for all \(u,t.\) Hence there are at most \(q\) such tuples, which together with the normalization \((nq)^{-\alpha/2} \leq n^{-1}\) yields the desired bound (i.e., \(C(\alpha) \leq C(\alpha) \cdot n^{Q-1}\)).
     \par
     \((ii)\) In the cycles, there are two types of (undirected) edges \(uv\) incident with \(i_{11}\) and having \(s_{111}\) as their associated integer: either \(u=v=i_{11},\) or \(u=i_{11},v \ne i_{11}.\) Since the exponent of \(X_{s_{111}i_{11}}\) in the contribution of interest is even, there is an even number of edges of the latter type, entailing they can be split into pairs, and the former type can be split into pairs of equal edges (i.e., form pairs by duplicating each such edge). Every pair in this decomposition will be reduced to at most one edge while keeping all edges arranged in a collection of cycles: the contribution of the final configuration will correspond to the remaining factors (i.e., not equal to \(X_{s_{111}i_{11}}\)) in the initial product, and the induction hypothesis can be then applied (the resulting configurations are nonempty as solely \((i)\) allows all edges to fall within this category). Take such a pair, and let \(\alpha'\) be the number of edges before the reduction described next, \(Q'\) the number of labeled vertices that are fixed in the new cycles, and \(L'\) the size of the set containing the fixed vertices (that is, \(Q',L'\) are the new values of \(Q,L:=|\{i_{hj},1 \leq h \leq Q, 1 \leq j \leq L_h\}|,\) respectively, after the forthcoming procedure). It is shown next that each edge reduction preserves the desired upper bound (i.e., the bound for the new configuration provides the desired bound for initial one), and this will suffice to complete the induction step. %There are two possibilities, depending on whether the edges in the pair belong %\(I.\) 
     %to the same cycle, or not. %\(II.\) 
     %to different cycles.
     \vspace{0.2cm}
    \par
    \(I.\) The two edges in the pair belong to the same cycle. Take first the case in which the two edges belong to the second category described above (i.e., each has solely one endpoint equal to \(i_{11}\)), and use one of the following two merges. Suppose a cycle \((i_1,i_2,\hspace{0.05cm}...\hspace{0.05cm},i_m,i_1)\) has \(s_1\) associated to \((i_1,i_2),(i_t,i_{t+1})\) and \(i_1 \in \{i_t,i_{t+1}\}\) with \(t>1.\) If \(i_t=i_1,\) then reduce the original cycle to
    \begin{equation}\label{merge1}\tag{\(M1\)}
    (i_2,i_3,\hspace{0.05cm}...\hspace{0.05cm},i_{t-1},i_1,i_{m},i_{m-1},\hspace{0.05cm}...\hspace{0.05cm},i_{t+1},i_2)
    \end{equation}
    (i.e., replace \((i_1,i_2),(i_t,i_{t+1})=(i_1,i_{t+1})\) by \((i_2,i_{t+1})\));  else, \(i_{t+1}=i_1,\) and create two new cycles, %(potentially empty) new cycles, %(some potentially empty), 
    \begin{equation}\label{merge2}\tag{\(M2\)}
    (i_2,i_3,\hspace{0.05cm}...\hspace{0.05cm},i_{t-1},i_{t},i_2), \hspace{0.5cm} (i_{t+1},i_{t+2},\hspace{0.05cm}...\hspace{0.05cm},i_{m},i_1).
    \end{equation}
    In both situations, associate to the new edge (\((i_2,i_{t+1})\) or \((i_2,i_t)\)) the integer \(s_1\) to guarantee that these new configurations will have the same contributions (i.e., product of powers of \((X_{ij})_{1 \leq i \leq p, 1 \leq j \leq n}\)) as the original one apart from a missing factor of \(X_{s_1i_1}^2.\) Lastly, when the two edges belong to the first category described above (i.e., they are duplicates of the same edge \(uv\) with \(u=v=i_{11}\)), the reduction is even simpler: under the same notation, \(i_2=i_1,\) and the cycle can be reduced to
    \begin{equation}\label{merge3}\tag{\(M3\)}
    (i_2,i_3,\hspace{0.05cm}...\hspace{0.05cm},i_{m-1},i_{m},i_2),
    \end{equation}    
    It remains to see how \(Q',L'\) change for these edge reductions, (\ref{merge1}), (\ref{merge2}), (\ref{merge3}).
    \vspace{0.2cm}
    \par
    \textit{Case (\ref{merge1}):} no new cycle is created. If the two edges are the last ones remaining in the cycle, then the two other endpoints are equal to some \(v,\) and because there are at most \(\alpha' n^{z} q\) choices for \(v,s_{111}\) with
    \begin{center}
        \(z=0\) if \(v\) is a fixed vertex\footnote{A fixed vertex is a vertex among \((i_{hj})_{h,j}.\)}, or \(z=1\) else,
    \end{center}
     the bound follows from the induction hypothesis: %\[nq \cdot (nq)^{-1} \cdot C_1(\alpha) \cdot C(\alpha)\cdot n^{Q'-L'}=C'(\alpha) \cdot n^{Q-L}\]
    \[\alpha' n^{z} q\cdot (nq)^{-1}  \cdot C(\alpha'-2)\cdot n^{Q'-L'} \leq C(\alpha) \cdot n^{z-1} n^{(Q-1)-(L-2+z)}=C(\alpha) \cdot n^{Q-L}\]
     as there is a saving of \((nq)^{-1}\) from the normalization of the edges, \(Q'=Q-1,\) and \(L' \geq L-2+z\) (one cycle is dropped, and at most \(1+(1-z)\) fixed vertices are lost). Suppose next the initial cycle has more than \(2\) edges: then \(Q'=Q,L'=L,\) and the induction hypothesis with the saving of \((nq)^{-1/2} \leq n^{-1}\) from the edge reduction renders the desired claim:
     \begin{equation}\label{bdm1}
         (nq)^{-1/2} \cdot C(\alpha'-2)\cdot n^{Q'-L'} \leq C(\alpha) \cdot n^{-1}n^{Q-L}=C(\alpha) \cdot n^{Q-L-1}
     \end{equation}
     (the new cycle will have at least a fixed vertex because no vertex is lost).
    \vspace{0.2cm}
    \par
    \textit{Case (\ref{merge2}):} a second cycle is created. There are three possibilities\footnote{A cycle is empty if it has no edges, i.e., a vertex.}, \((iii)\) both cycles empty, \((iv)\) exactly one cycle empty, and \((v)\) no cycle empty.
    \par
    \((iii)\) Similarly to the case (\ref{merge1}), the induction hypothesis can be applied:
    \[(nq)^{-1} \cdot \alpha' n^zq \cdot C(\alpha'-2) \cdot n^{Q'-L'} \leq C(\alpha) \cdot n^{z-1} \cdot n^{Q-1-(L-2+z)}=C(\alpha) \cdot n^{Q-L}\]
    with \(z\) as defined above insomuch as there is a saving of \((nq)^{-1}\) from deleting the edges, there are at most \(\alpha' n^z\) possibilities for \(v\) (the other endpoint of the edge), %(\(z \in \{0,1\}\) as defined above), 
    \(q\) choices for \(s_{111},\) \(Q'=Q-1,\) \(L' \geq L-1-(1-z).\)
    \par
    \((iv)\) In this situation, \(Q'=Q.\) If the remaining cycle has a fixed vertex, then the induction hypothesis gives the desired bound from
    \[(nq)^{-1/2} \cdot C(\alpha'-2)n^{Q'-L'} \leq C(\alpha) \cdot n^{-1+Q-(L-1)}=C(\alpha) \cdot n^{Q-L}\]
    by using \(L' \geq L-1,\) and the saving of \((nq)^{-1/2} \leq n^{-1}\) produced by the edge reduction. Suppose next that the remaining cycle does not have a fixed vertex. Then the empty cycle corresponds to a fixed vertex (whereby there is no need to choose it), and fix one of the vertices of the nonempty one. If this choice is not among the existing fixed vertices (before the merge), then for such configuration, \(Q''=Q'=Q,L''=L,\) and the induction hypothesis can be used yielding
    \[n \cdot (nq)^{-1/2} \cdot C(\alpha'-2)n^{Q''-L''} \leq C(\alpha) \cdot n^{Q''-L''}=C(\alpha) \cdot n^{Q-L},\]
    the first factor accounting for the additional fixed vertex for which there are at most \(n\) possibilities (the extra quotation marks denote the change made to the configuration by fixing a vertex). Else, the new fixed vertex is an element of a set of size at most \(\alpha',\) and the induction hypothesis can be employed together with \(L'' \geq L-1,\)
    \[\alpha' \cdot (nq)^{-1/2} \cdot C(\alpha'-2)n^{Q''-L''} \leq C(\alpha) \cdot n^{-1+Q-(L-1)}=C(\alpha) \cdot n^{Q-L}.\]
    \par
    \((v)\) If both cycles have at least a fixed vertex, then \(Q'=Q+1,L'=L,\) and the induction hypothesis gives anew the desired bound as   %\textcolor{red}{\textbf{HERE: need the else above because more vertices are fixed and so property above can be dropped}}
    \[(nq)^{-1/2} \cdot C(\alpha'-2)n^{Q'-L'} \leq C(\alpha) \cdot n^{-1+Q+1-L}=C(\alpha) \cdot n^{Q-L}.\]
    Else, exactly one of them does not have a fixed vertex, and thus the initial cycle had solely a fixed vertex: fix one of vertices of the cycle without a fixed vertex. Similarly to \((iv)\) above, when this new vertex is not among the fixed ones initially, the induction hypothesis yields the bound
    \[n \cdot (nq)^{-1/2} \cdot C(\alpha'-2) \cdot n^{Q''-L''} \leq C(\alpha) \cdot n^{Q-L}\]
    because \(Q''=Q+1,L''=L+1.\) Otherwise, the induction hypothesis can be used together with the new vertex being an element of a set of size at most \(\alpha',\) and
    \[\alpha' \cdot (nq)^{-1/2} \cdot C(\alpha'-2)n^{Q''-L''} \leq C(\alpha) \cdot n^{-1+(Q+1)-L}=C(\alpha) \cdot n^{Q-L}.\]
    %\vspace{0.1cm}
    \par
    \textit{Case (\ref{merge3}):} one edge with identical endpoints is dropped. When the cycle to which it belongs has at least \(2\) edges, \(Q'=Q,L'=L,\) %(the cycle continues to exist as solely one edge is erased),
    and otherwise \(Q'=Q-1,L' \geq L-1:\) in both situations, the induction hypothesis can be used alongside \(Q'-L' \leq Q-L,\) with the saving \((nq)^{-1/2}\) for the edge deletion accounting for choosing the assigned integer \(s_{111}\) insofar as \(q \cdot (nq)^{-1/2}=2^{1/2}.\) 
    \vspace{0.2cm}
    \par
    \(II.\) The two edges in the merge belong to different cycles. The two cycles will be merged into one, and a new edge will be formed similar to that in (\ref{merge1}): assume without loss of generality that the cycles are 
    \[(i_1,i_2,\hspace{0.05cm}...\hspace{0.05cm},i_{a},i_1),\hspace{0.5cm} (j_1,j_2,\hspace{0.05cm}...\hspace{0.05cm},j_{b},j_1)\] 
    with \(i_1=j_1,\) and \((i_1,i_2),(j_1,j_2)\) having the same associated integer (this can be guaranteed by relabeling the vertices and changing the orientation of at most one of the cycles), and the new cycle becomes 
    \[(i_1,i_{a},i_{a-1},\hspace{0.05cm}...\hspace{0.05cm},i_{2},j_2,j_3,\hspace{0.05cm}...\hspace{0.05cm},j_b,j_1).\] 
    Hence \(Q'=Q-1\) (the resulting cycle is not empty due to \(a+b \geq 3:\) otherwise one of the edges would be a loop, absurd), and \(L'=L\) (no vertex is gone),
    inequalities that together with the saving \((nq)^{-1/2}\) and the induction hypothesis yield the desired bound:
    \begin{equation}\label{caseii}
        (nq)^{-1/2} \cdot C(\alpha'-2)\cdot n^{Q'-L'} \leq C(\alpha) \cdot n^{-1}\cdot n^{Q-1-L}=C(\alpha) \cdot n^{Q-L-2}.
    \end{equation}
    \par
    The induction step is complete, concluding the proof of the lemma. 
\end{proof}

\textbf{Remarks:} For \(Q=1,\) (\ref{entryineqgen}) can be rewritten as
\begin{equation}\label{entryineq}
    \mathbb{E}[(A^{\alpha_1})_{i_1i_2}(A^{\alpha_2})_{i_2i_3}...(A^{\alpha_L})_{i_{L}i_1}] \leq K \cdot C(\alpha) \cdot n^{-L+1}
\end{equation}
when \((i_j)_{1 \leq j \leq L}\) are pairwise distinct, an inequality that is tight in the sense that in such cases,
\begin{equation}\label{lbde}
    \mathbb{E}[(A^{\alpha_1})_{i_1i_2}(A^{\alpha_2})_{i_2i_3}...(A^{\alpha_L})_{i_{L}i_1}] \geq 2^{1-\alpha/2} \cdot n^{-L+1}:
\end{equation}
attach the same integer to all edges (i.e., \(s_{1jt}=s\) for all \(j,t\)), and let the interior vertices \((r_{1ju})\) be arbitrary. %conditional on each being distinct from its neighbors (to preserve the validity of (\ref{formpow})). 
Since the number of the latter is 
\[\sum_{1 \leq j \leq L}{(\alpha_j-1)}=\alpha-L,\] 
and the expectation of each underlying tuple is at least \(1\) by Lyapunov's inequality and \(\mathbb{E}[X_{is}^2]=1,\) it follows that their overall contribution is at least 
\[(nq)^{-\alpha/2} \cdot q \cdot n^{\alpha-L}=2^{1-\alpha/2} \cdot n^{-L+1}.\]
%((\ref{formpow}) holds when \(i_j \ne i_{j+1},\) and the values \(r_{1tj}\) can be chosen one at a time, each selection discarding at most two elements of \(\{1,2,\hspace{0.05cm}...\hspace{0.05cm},q\}\)). 
\par
In general, for \(Q \in \mathbb{N},\) (\ref{entryineqgen})  is tight in a similar sense when \((i_{hj})_{1 \leq h \leq Q, 1 \leq j \leq L_h}\) are pairwise distinct (i.e., there is a lower bound of order \(n^{Q-\sum_{1 \leq h \leq Q}{L_h}}\) when \(\alpha=O(1)\)) by using similar choices for each of the \(L\) factors in the product. %Lastly, notice that (\ref{entryineqgen})  fails to hold when the vertices of the cycles are not pairwise distinct: any finite collection of cycles can be decomposed into cycles with pairwise distinct vertices (take a decomposition of cycles whose union is the given collection and with as many cycles as possible), and insofar as the bound is tight for the latter, it cannot hold for the former (the bound for the former is at most \(C(\alpha)n^{-1}\) times the one for the latter).

\subsection{Products of Mixed Traces}\label{prodmt}

This subsection consists of the proof of Proposition~\ref{proptr4} under the additional assumption (\ref{sym}). Note this result is an extension of Proposition~\ref{proptr} insofar as the latter is the special case \(L_1=0\) of the former.% corresponding to \(L_1=0.\) 
 
\begin{proof}[Proof of Proposition~\ref{proptr4} under (\ref{sym})]
    Suppose (\ref{sym}) holds: similarly to the previous arguments for Proposition~\ref{proptr} and Lemma~\ref{lemmaprod} (see subsections~\ref{proptrsect}-\ref{proptrsect4}), the dependence on \(K\) is dropped from the bounds, and solely that on \(n,L,L_1,\alpha\) will be tracked.%\textcolor{red}{\textbf{HERE}} % (induction is used and (\ref{}). %\textcolor{red}{need l-l2/2; the off diagonal can be dropped; question on linear statistics out too??}
    \par
    Use the decompositions of traces into products of entries of \((A_{jl})_{1 \leq j \leq L, 1 \leq l \leq s_j}\) from %employed in %the proof of Proposition~\ref{proptr} under (\ref{sym}) in 
    subsection~\ref{proptrsect} to write the product of interest as a sum of terms of the form
    \[\prod_{1 \leq j \leq L}{((A_{j1})_{i_{j1}i_{j2}}(A_{j2})_{i_{j2}i_{j3}}...(A_{js_j})_{i_{js_j}i_{j1}}-\mathbb{E}[(A_{j1})_{i_{j1}i_{j2}}(A_{j2})_{i_{j2}i_{j3}}...(A_{js_j})_{i_{js_j}i_{j1}}] \cdot \chi_{j \leq L_1})},\]
    %\[\prod_{1 \leq j \leq L_1}{((A_{j1})_{i_{j1}i_{j2}}(A_{j2})_{i_{j2}i_{j3}}...(A_{js_j})_{i_{js_j}i_{j1}}-\mathbb{E}[(A_{j1})_{i_{j1}i_{j2}}(A_{j2})_{i_{j2}i_{j3}}...(A_{js_j})_{i_{js_j}i_{j1}}])} \cdot \prod_{L_1< j \leq L}{(A_{j1})_{i_{j1}i_{j2}}(A_{j2})_{i_{j2}i_{j3}}...(A_{js_j})_{i_{js_j}i_{j1}}},\]
    and decompose each such term %is decomposed 
    further into a linear combination of products with factors among
    \[\prod_{i,j}{X_{ij}^{a_{ij}}}, \hspace{0.5cm} \prod_{i,j}{X_{ij}^{a_{ij}}}-\prod_{i,j}{\mathbb{E}[X_{ij}^{a_{ij}}]} \hspace{0.5cm} ((a_{ij})_{i,j} \subset \mathbb{Z}_{\geq 0}).\] 
    The expectation of interest thus becomes a sum over tuples \((i_{jk},r_{jk})_{1 \leq j \leq L,1 \leq k \leq s_j},\) where the contribution of 
    \[(A_{jk})_{i_{jk}i_{j(k+1)}}=(nq)^{-1/2}\chi_{i_{jk} \neq i_{j(k+1)}}\sum_{r=(l-1)q+t,1 \leq t \leq q}{X_{ri_{jk}}X_{ri_{j(k+1)}}}\] 
    is \((nq)^{-1/2}\chi_{i_{jk} \neq i_{j(k+1)}} \cdot X_{r_{jk}i_{jk}}X_{r_{jk}i_{j(k+1)}}\) for \(A_{jk}=A_{l,o}.\) Solely the isomorphism class\footnote{Tuples \((i_t)_{1 \leq t \leq T},(j_t)_{1 \leq t \leq T}\) are isomorphic if \(i_{r}=i_s \Leftrightarrow j_r=j_s\) for all \(1 \leq r,s \leq T.\)} of such tuples matters below, and since their number is bounded in \(S,\) it suffices to analyze these classes one at a time and show each contributes at most \(C(S) \cdot n^{L-L_1}\) (due to the triangle inequality for \(|\mathbb{E}[\cdot]|\)). To do so, an additional degree of generality is needed: for a collection of real-valued random variables \((X_t)_{t \in T},\) and \(a,b \in \mathbb{R},(a_t,b_t)_{t \in T} \subset \mathbb{Z}_{\geq 0},\) call polynomials\footnote{This notion %of \(x\)-dependence 
    requires using polynomials instead of random variables to ensure it is well-defined: e.g., \(X_t^2,X_t\) are \(x\)-dependent, but \(1,X_t\) are not, even when \(X_t^2=1.\)}%n \(\mathbb{R}[(X_t)_{t \in T}]\)
    \[\prod_{t \in T}{X_{t}^{a_{t}}}-a, \hspace{0.5cm} \prod_{t \in T}{X_{t}^{b_{t}}}-b \hspace{0.5cm} (a,b \in \mathbb{R}, (a_t,b_t)_{t \in T} \subset \mathbb{Z}_{\geq 0})\] 
    \textit{x-dependent} if there exists \(t_0 \in T\) with \(a_{t_0} \geq 1, b_{t_0} \geq 1,\)  and more generally, call two (finite) products of factors of this type \textit{x-dependent} if there exist two factors, one from each, that are \(x\)-dependent. Although \(x\)-dependence does not exclude independence even when \((X_{t})_{t \in T}\) are independent (e.g., when \(X,Y\) are independent Rademacher random variables, \(X,XY\) are both \(x\)-dependent and independent), the lack of \(x\)-dependence entails independence when \((X_{t})_{t \in T}\) are independent. In what follows, \(x\)-dependence will be used for the collection \((X_{t})_{t \in T}:=(X_{ij})_{1 \leq i \leq p, 1 \leq j \leq n}.\)
    \par
    It is shown next that the contribution of any isomorphism class \(\mathcal{I}\) in which at least \(L_2\) factors among its \(L\) components are \(x\)-dependent on the product of the rest is at most \(C(S) \cdot n^{L-L_2}.\) This will suffice since the components with \(L_2<L_1\) have vanishing expectations (not \(x\)-dependent implies independent, whereby one factor will be centered and independent of the rest of the product, making the entire expectation \(0\)), and for the components with \(L_2 \geq L_1,\) the result will follow from %\(L_2 \leq L \leq S,\) and 
    \(C(S) \cdot \sum_{L_2 \geq L_1}{n^{L-L_2}} \leq 2C(S) \cdot n^{L-L_1}.\) 
    \par
    Suppose at most \(L_1\) factors are centered\footnote{By a slight abuse of notation: this value \(L_1\) is not necessarily the original value \(L_1.\)} (when the expectation of a factor vanishes, the factor could count as either centered or uncentered, depending on whether it is denominated as centered or uncentered), and use induction on \(L_3:=L_2+L_1 \in \mathbb{Z}_{\geq 0}.\) Proposition~\ref{proptr} gives the desired bound when \(L_2=L_1=0,\) and it is thus assumed that \(L_2 \geq 1, L_2 \geq L_1\) (the case \(L_2<L_1\) is immediate from the previous paragraph). Hence the base case \(L_3=0\) is immediate as it implies \(L_2=L_1=0.\) Consider now the induction step with \(L_3,L_2 \geq 1.\) Suppose that exactly \(L_2\) factors are \(x\)-dependent on the product of the rest (\(L_2\) can be taken to be exactly this number since the larger \(L_2,\) the harder/finer the desired bound), and when \(L_1 \geq 1,\) all centered factors must be among the \(L_2\) aforesaid (else, the expectation vanishes as the lack of \(x\)-dependence entails independence): this allows assuming without loss of generality that the first factor belongs to the latter category as well as to the former when \(L_1 \geq 1.\) 
    \par
    Let \(\mathcal{G}\) be the simple undirected graph on \(\{1,2,\hspace{0.05cm}...\hspace{0.05cm},L\}\) with an edge between \(i\) and \(j\) when the \(i^{th}\) and \(j^{th}\) factors are \(x\)-dependent, and note that \(1\) is not an isolated vertex (the first factor is \(x\)-dependent on the product of the other factors).
    \vspace{0.2cm}
    \par
     \textbf{1.} \(L_1 \geq 1.\)
     \par
     Let \(\{v_1,v_2,\hspace{0.05cm}...\hspace{0.05cm},v_d\} \subset \{2,3,\hspace{0.05cm}...\hspace{0.05cm},L\}\) be the set of vertices in \(\mathcal{G}\) that have degree \(1\) and are adjacent to \(1.\) Use the triangle inequality to split the quantity of interest into two, that is,
    \[|\sum_{\mathcal{C} \in \mathcal{I}}{\mathbb{E}[(X_\mathcal{C}-\mathbb{E}[X_\mathcal{C}])Y_\mathcal{C}]}| \leq \sum_{\mathcal{C} \in \mathcal{I}}{|\mathbb{E}[X_\mathcal{C}Y_\mathcal{C}]|}+\sum_{\mathcal{C} \in \mathcal{I}}{\mathbb{E}[X_\mathcal{C}] \cdot |\mathbb{E}[Y_\mathcal{C}]|},\]
    where \(X_\mathcal{C}\) is the uncentered contribution (i.e., a monomial) of the first factor, and \(Y_\mathcal{C}\) is the product of the remaining \(L-1\) factors. %remainder of the product. 
    For the first sum, use the induction hypothesis insofar as for these new configurations, 
    \[L'=L, \hspace{0.5cm} L_2'=L_2, \hspace{0.5cm} L_1'=L_1-1, \hspace{0.5cm} L_3'=L_2'+L_1'=L_3-1\]
    (i.e., the first factor becomes uncentered), while for the second, consider whether \(d=0\) or \(d \geq 1.\)
    \vspace{0.2cm}
    \par
    \textbf{1.1.} \(d=0.\)
    \par
    Let \(\mathcal{P}(X_\mathcal{C},Y_\mathcal{C})=Y_\mathcal{C},\) %and 
    \(\mathcal{I}_0 \subset \mathcal{I}\) with image under \(\mathcal{P}\) its range\footnote{The random variables \(Y_\mathcal{C}\) are seen as elements of \(\mathbb{R}[(X_t)_{t \in T}]\) to ensure equalities among them are equivalent to equalities of tuples.}, i.e., \(\{Y_\mathcal{C}, \mathcal{C}\in \mathcal{I}\}=\{Y_{\mathcal{C}_0}, \mathcal{C}_0 \in~ \mathcal{I}_0\},\) and restriction \(\mathcal{P}|_{\mathcal{I}_0}\) injective (\(\mathcal{P}\) is not necessarily injective, e.g., consider monomial contributions in \(D_{ij}D_{jl}D_{li},D_{ij}^2\) such as
    \(X_\mathcal{C}=(nq)^{-3/2}X_{si}^2X_{sj}^2X_{sl}^2, Y_\mathcal{C}=(nq)^{-1}X_{si}^2X_{sj}^2).\) %for \(D=A_{1,o}\)).
    \par
    The remaining factors (i.e., those forming \(Y_\mathcal{C}\)) form a configuration with 
    \[L'=L-1,\hspace{0.5cm} L_2'=L_2-1,\hspace{0.5cm} L_1'=L_1-1,\hspace{0.5cm} L_3'=L_2'+L_1'=L_3-2\]
    (i.e., deleting \(1\) does not create any isolated vertices in \(\mathcal{G},\) whereby the vertices with at least a neighbor in \(\mathcal{G}\) preserve this property in the graph induced by \(\{2,3,\hspace{0.05cm}...\hspace{0.05cm},L\}\)), and the induction hypothesis can be used (\(L' \geq 1\) insofar as \(L_2 \geq 1\) entails \(L \geq 2\)) yielding %to get
    \[\sum_{\mathcal{C}_0 \in \mathcal{I}_0}{|\mathbb{E}[Y_{\mathcal{C}_0}]|} \leq C(S-1) \cdot n^{L'-L'_2}=C(S-1) \cdot n^{L-L_2}.\]
    Since \(X_\mathcal{C}\) and \(Y_\mathcal{C}\) are \(x\)-dependent, there exists \(X_{sr}\) that appears in both of them: hence \(X_\mathcal{C}\) comes from the decomposition of \(D_{rj}B_{jr}\) for some \(1 \leq j \leq n,\) \(j \ne r,\) \(D \in \{A_{kl},1 \leq k \leq L, 1 \leq l \leq s_j\},\) %and \(r\) among the fixed (a function of \(Y_\mathcal{C}\)), 
    namely,
    \[X_\mathcal{C}=(nq)^{-1/2}X_{sr}X_{sj}\tilde{X}(B_{jr})\]
    with \(\tilde{X}(B_{jr})\) a monomial in the decomposition of \(B_{jr}:\) insomuch as \(Y_{\mathcal{C}}\) is fixed, there are at most \(C(S)\) possibilities for \(D,r,s.\)
    Notice that
    \begin{equation}\label{csin}
        |\mathbb{E}[\sum_{1 \leq i \leq T}{Y_iZ_i}]| \leq \sqrt{\mathbb{E}[\sum_{1 \leq i \leq T}{Y_i^2}] \cdot \mathbb{E}[\sum_{1 \leq i \leq T}{Z_i^2}]}:
    \end{equation}
    the inequality is clear when the right-hand side is \(0\) or \(\infty;\) otherwise for all \(\epsilon>0,\)
    \[|\mathbb{E}[\sum_{1 \leq i \leq T}{Y_iZ_i}]| \leq \sum_{1 \leq i \leq T}{\mathbb{E}[|Y_iZ_i|]} \leq \frac{1}{2}\sum_{1 \leq i \leq T}{(\epsilon \mathbb{E}[Y^2_i]+\frac{1}{\epsilon}\mathbb{E}[Z^2_i])}=\frac{\epsilon}{2} \cdot \mathbb{E}[\sum_{1 \leq i \leq T}{Y_i^2}]+\frac{1}{2\epsilon} \cdot \mathbb{E}[\sum_{1 \leq i \leq T}{Z_i^2}],\]
    and 
    \[\epsilon=\sqrt{\frac{\mathbb{E}[\sum_{1 \leq i \leq T}{Z_i^2}]}{\mathbb{E}[\sum_{1 \leq i \leq T}{Y_i^2}]}}\] gives the claimed bound. Inequality (\ref{csin}) then yields that
    \begin{equation}\label{time1}
        \sum_{\mathcal{C}: Y_{\mathcal{C}}=Y_{\mathcal{C}_0}}{\mathbb{E}[X_\mathcal{C}]} \leq C(S)\max_{D,B,r,s}{|\mathbb{E}[\sum_{1 \leq j \leq n, j \ne r}{(nq)^{-1/2}X_{sr}X_{sj}\tilde{X}(B_{jr})}]|} \leq
    \end{equation}
    \[\leq C(S)\max_{D,B,r,s}{\sqrt{\mathbb{E}[(nq)^{-1}\sum_{1 \leq j \leq n,j \ne r}{X^2_{sr}X^2_{sj}}] \cdot \mathbb{E}[\sum_{1 \leq j \leq n,j \ne r}{(\tilde{X}(B_{rj}))^2}]}} \leq C(S) \cdot \max_{B}{\sqrt{q^{-1} \cdot \mathbb{E}[tr(B^2)]}} \leq C'(S),\]
    via Proposition~\ref{proptr} for \(B^2,\) 
    \[\mathbb{E}[tr(B^2)] \leq C(S-2) \cdot n \leq C(S-2) \cdot q\] 
    (if \(B\) is an empty product, then the result holds as well since \(tr(I)=n \leq q\)). The desired bound ensues from %from
    \[\sum_{\mathcal{C} \in \mathcal{I}}{\mathbb{E}[X_\mathcal{C}] \cdot |\mathbb{E}[Y_\mathcal{C}]|}=\sum_{ \mathcal{C}_0 \in \mathcal{I}_0}{(\sum_{\mathcal{C}: Y_{\mathcal{C}}=Y_{\mathcal{C}_0}}{\mathbb{E}[X_\mathcal{C}]}) \cdot |\mathbb{E}[Y_{\mathcal{C}_0}]|} \leq C'(S)\sum_{ \mathcal{C}_0 \in \mathcal{I}_0}{|\mathbb{E}[Y_{\mathcal{C}_0}]|} \leq C'(S) \cdot C(S-1) \cdot n^{L-L_2}.\]
    \par
    \textbf{1.2.} \(d \geq 1.\) 
    \par
    The factors with original positions in \(\{v_1,v_2,\hspace{0.05cm}...\hspace{0.05cm},v_d\}\) are independent of the rest (\(1\) being excluded) insofar as each is adjacent only with \(1\) in \(\mathcal{G}.\) If any of them is centered, then the expectations vanish (\(\mathbb{E}[Y_\mathcal{C}]=0,\) and so such configurations make no contribution): suppose next all are uncentered, and denote by \(P_{12},P_{22}\) their product and the product of the remaining factors (i.e., those corresponding to indices in \(\{j: 2 \leq j \leq L, j \not \in \{v_1,v_2,\hspace{0.05cm}...\hspace{0.05cm},v_d\}\}\)), respectively. Since \(P_{12},P_{22}\) are independent, it follows that
    \[\mathbb{E}[X_\mathcal{C}] \cdot |\mathbb{E}[Y_{\mathcal{C}}]|=\mathbb{E}[X_\mathcal{C}] \cdot \mathbb{E}[P_{12}] \cdot |\mathbb{E}[P_{22}]|.\]
     Take \(\mathcal{P}_2(X_\mathcal{C},Y_{\mathcal{C}})=P_{22}\) for such \(\mathcal{C} \in \mathcal{I},\) and let
     \(\mathcal{I}_1 \subset \mathcal{I}\) have its image under \(\mathcal{P}_2\) its range and the restriction  \(\mathcal{P}_2|_{\mathcal{I}_1}\) injective. Define similarly \(\mathcal{I}_2 \subset \mathcal{I}\) for \(\mathcal{P}_3(X_\mathcal{C},Y_{\mathcal{C}})=(X_\mathcal{C},P_{12}).\)
     The configuration underlying \(P_{22}\) has %the product of factors with indices in \(\{j: 2 \leq j \leq L, j \not \in \{v_1,v_2,\hspace{0.05cm}...\hspace{0.05cm},v_d\}\}\) has  
    \[L'=L-d-1,\hspace{0.5cm} L_2'=L_2-d-1, \hspace{0.5cm} L_1'=L_1-1, \hspace{0.5cm} L'_3=L_1'+L_2'=L_3-d-2,\] 
    and thus the induction hypothesis yields %\textcolor{red}{summation is off}
    \[\sum_{\mathcal{C}_1 \in \mathcal{I}_1}{|\mathbb{E}[P_{22}]|} \leq 
    C(S-1)n^{L'-L_2'}=
    C(S-1)n^{L-L_2}.\]
    Because
    \[\sum_{\mathcal{C} \in \mathcal{I}}{\mathbb{E}[X_\mathcal{C}] \cdot |\mathbb{E}[Y_\mathcal{C}]|}=\sum_{\mathcal{C} \in \mathcal{I}}{\mathbb{E}[X_\mathcal{C}] \cdot \mathbb{E}[P_{12}] \cdot |\mathbb{E}[P_{22}]|} \leq\]
    \[\leq \sum_{\mathcal{C} \in \mathcal{I}_2}{\mathbb{E}[X_\mathcal{C}] \cdot \mathbb{E}[P_{12}] \cdot (\sum_{\mathcal{C}_1 \in \mathcal{I}_1}{|\mathbb{E}[P_{22}]|})} \leq C(S-1)n^{L-L_2} \cdot \sum_{\mathcal{C} \in \mathcal{I}_2}{\mathbb{E}[X_\mathcal{C}] \cdot \mathbb{E}[P_{12}]},\]
    it suffices thus to show that
    \[\sum_{\mathcal{C} \in \mathcal{I}_2}{\mathbb{E}[X_\mathcal{C}] \cdot \mathbb{E}[P_{12}]} \leq C(S-1).\]
    Since both \(X_\mathcal{C},P_{12}\) are monomials, independence and \(\mathbb{E}[X^a] \cdot \mathbb{E}[X^b] \leq \mathbb{E}[X^{a+b}]\) for \(a,b \in \mathbb{N}, X\overset{d}{=}-X\) (both sides vanish if \(a\) or \(b\) is odd; otherwise, Lyapunov's inequality can be used) entail that
    \begin{equation}\label{submultt}
        \sum_{\mathcal{C} \in \mathcal{I}_2}{\mathbb{E}[X_\mathcal{C}] \cdot \mathbb{E}[P_{12}]} \leq \sum_{\mathcal{C} \in \mathcal{I}_2}{\mathbb{E}[X_\mathcal{C}P_{12}]}.
    \end{equation}
    Induction on \(d\) gives that the product of entries of \((A_{jl})\) in the factors with indices in \(\{1,v_1,v_2,\hspace{0.05cm}...\hspace{0.05cm},v_d\}\) can be written as a trace term (use part \((b)\) in the proof presented in subsection~\ref{proptrsect}), whereby
    \[\sum_{\mathcal{C} \in \mathcal{I}_2}{\mathbb{E}[X_\mathcal{C}P_{12}]}\leq C(S-1)\]
    will be a consequence of the case \(L_1=0\) below insofar as for these \(d+1\) products, %\textcolor{red}{use parent products and use p2 in the previous sum as well} 
    \[L'=d+1, \hspace{0.5cm} L_1'=0, \hspace{0.5cm} L_2'=d+1, \hspace{0.5cm} L_3'=L_1'+L_2'=d+1 \leq L_2=L_3-L_1 \leq L_3-1.\] 
    \par
    \textbf{2.} \(L_1=0.\)
     \par
    Take a factor that is \(x\)-dependent on the product of the rest. Similarly to the case \textbf{1.2.} above, it can be merged with another factor (via part \((b)\) in subsection~\ref{proptrsect}), and for the resulting configuration,
    \[L'=L-1, \hspace{0.5cm} L_2' \in \{L_2-2,L_2-1\}\]
    (the preimages of each such configuration will have sizes bounded in \(S,\) causing thus no issue).
    If \(L_2'=L_2-1,\) then the induction hypothesis can be used as \(L_3'=L_1'+L_2'=0+L_2-1=L_3-1\) and \(L'-L_2'=L-L_2.\) Else, \(L_2'=L_2-2,\) whereby the new product (obtained by the merge aforesaid) is independent of the rest because it is not \(x\)-dependent on it. Hence the \(L_2\) factors that are \(x\)-dependent on the rest can be split into pairs with this property (otherwise \(L_2'=L_2-1\) by the construction above for one of them), and it suffices to show the result holds when \(L=L_2=2\) (use independence, and Proposition~\ref{proptr} for the remaining \(L-L_2\) factors, each being independent of the rest). Suppose next \(L=L_2=2.\)
    \par
    Since the two products are \(x\)-dependent, the products of entries of \((A_{jl})\) from which they are pulled is of the form %can be merged into a trace term via part \((b)\) aforesaid, i.e.,
    \begin{equation}\label{mergedd}
        D_{ir_1}(M_1)_{r_1i} \cdot D_{lr_1}(M_2)_{r_1l}=D_{ir_1}D_{r_1l}(M_2)_{r_1l}(M_1)_{r_1i}
    \end{equation}
    for some matrix \(D=A_{a,o},\) %and \(x\)-dependence entails that for the product of entries of \((A_{jl})\) underlying these monomials, there are two consecutive factors of \(D\) whose contributions are incident edges with a shared assigned integer (yielded by a common factor \(X_{r_1s_1}:\) edges here are given by the entries of the matrix, terminology justified by the rationale in subsections~\ref{proptrsect} and \ref{proptrsect4}). 
    and because the two factors are \(x\)-dependent, \(D_{ir_1}D_{r_1l}\) can be replaced by
    \[(nq)^{-1}\sum_{s \in S}{X_{si}X_{sl}X^2_{sr_1}}\]
    for \(S=S(a)=\{s+(a-1)q, 1 \leq s \leq q\}.\)
    Inequality (\ref{csin}) yields the following upper bound,
    \begin{equation}\label{time2}
        \sqrt{(nq)^{-2}\sum_{i,l,r_1}{\mathbb{E}[(\sum_{s \in S}{X_{si}X_{sl}X^2_{sr_1}})^2]} \cdot \sum_{i,l,r_1}{\mathbb{E}[((M_2)_{r_1l})^2((M_1)_{r_1i})^2]}} \leq \sqrt{2\max_{s,i}{\mathbb{E}[X^8_{si}]} \cdot \mathbb{E}[tr(N)]} \leq C(S)n^{1/2}
    \end{equation}
    for \(N=M_2M_2^TM_1M_1^T:\)  the first inequality is due to
    \[(nq)^{-2}\sum_{i,l,r_1}{\mathbb{E}[(\sum_{s \in S}{X_{si}X_{sl}X^2_{sr_1}})^2]}=(nq)^{-2}\sum_{i,r_1}{\mathbb{E}[(\sum_{s \in S}{X^2_{si}X^2_{sr_1}})^2]}+(nq)^{-2}\sum_{i,l,r_1, i \neq l}{\mathbb{E}[(\sum_{s \in S}{X_{si}X_{sl}X^2_{sr_1}})^2]}\leq \]
    \begin{equation}\label{xineq}
        \leq (nq)^{-2} \cdot n^2 \cdot q^2\max_{s,i}{\mathbb{E}[X^8_{si}]}+(nq)^{-2} \cdot n^3 \cdot q\max_{s,i}{\mathbb{E}[X^6_{si}]} \leq 2\max_{s,i}{\mathbb{E}[X^8_{si}]},
    \end{equation}
    and the second is a consequence of
    \[((M_2)_{r_1l})^2((M_1)_{r_1i})^2=(M_2)_{r_1l}(M_2^T)_{lr_1}(M_1)_{r_1i}(M_1^T)_{ir_1}\]
    alongside \(\mathbb{E}[tr(N)] \leq C(S)n\) (if \(N\) is a nonempty product, use Proposition~\ref{proptr}; else, \(N=I,\) and \(\mathbb{E}[tr(N)]=n\)).
    Lastly, the factor \(n^{1/2}\) in the bound can be dropped
    by increasing \(C(S)\) insofar as the expectation of interest is a Laurent series in \(n.\)
    \vspace{0.2cm}
    \par
    The induction step and the proof are now complete.
\end{proof}

%\color{black}
\section{Removing symmetry 
}\label{removesym}

This section extends the proofs from the previous section by dropping the symmetry assumption (\ref{sym}). Subsection
\begin{itemize}
    \item \ref{introep} introduces the operator \(\mathbb{E}_+,\)
    \item \ref{subsect41} treats Lemma~\ref{lemmaprod},
    \item \ref{subsect42} %introduces the operator \(\mathbb{E}_+\) and 
    completes the proof of Proposition~\ref{proptr},
    \item \ref{subsect43} concludes the justification of Proposition~\ref{proptr4}.
\end{itemize}

\subsection{Operator \(\mathbb{E}_+\)}\label{introep}

A crucial property at the hour of justifying the special cases of Propositions~\ref{proptr}, \ref{proptr4} %covered 
in subsections~\ref{proptrsect}, \ref{proptrsect4} is
\[\mathbb{E}[\prod_{1 \leq s \leq L}{X_{i_sj_s}}] \geq 0\]
for all \((i_s,j_s)_{1 \leq s \leq L},\) a result that does not have a direct substitute when the random variables are not symmetric. To address this, treat the product of traces as an element of 
\[\mathbb{R}[(X_t)_{t \in T}]:=\mathbb{R}[(X_{ij})_{1 \leq i \leq n, 1 \leq j \leq p}],\] 
and define the following operator \(\mathbb{E}_{+}:\mathbb{R}[(X_t)_{t \in T}] \to [0,\infty),\)
\begin{equation}\label{defep}
    \mathbb{E}_{+}[a\prod_{i \in I}{X_i^{m_i}}]=|a|\prod_{i \in I}{(m_i-1)\mathbb{E}[|X_i|^{m_i}]}
\end{equation}
for \((m_t)_{t \in T} \subset \mathbb{Z}_{\geq 0},(m_i)_{i \in I} \subset \mathbb{N},I \subset T,\) %|I|<\infty,\) 
and extend \(\mathbb{E}_{+}\) linearly to all elements of \(\mathbb{R}[(X_t)_{t \in T}]\) by using their decompositions in linear combinations of pairwise distinct monomials,%\footnote{When \(X_i=0\) and \(m_i>0,\) take the value to be \(0,\) and otherwise, when one of the moments is infinite, take \(\mathbb{E}_{+}\) to be infinite as well.} (when one of the expectation is infinite, take \(\mathbb{E}_{+}\) to be infinite as well)
\footnote{By a slight abuse of notation, \((X_t)_{t \in T}\) denote both the generators of the polynomial ring (when are part of the argument of \(\mathbb{E}_{+}\)) as well as the original random variables (when evaluating expectations).} and \(\mathbb{E}_+[a]=|a|\) for \(a \in \mathbb{R}.\) 
\par
Lemma~\ref{lemmaeplus} below consists of some %key 
properties of \(\mathbb{E}_{+}\) that will be vital in the proofs of the aforesaid propositions under full generality.

\begin{lemma}\label{lemmaeplus}
    Let \(\mathbb{E}_{+}\) be defined on the polynomial ring \(\mathbb{R}[(X_t)_{t\in T}]\) as above. Then 
    \begin{equation}\label{subadd}
    \hspace{0.5cm} 1. \hspace{0.2cm}\mathbb{E}_{+}[P((X_t)_{t \in T})+Q((X_t)_{t \in T})] \leq \mathbb{E}_{+}[P((X_t)_{t \in T})]+\mathbb{E}_{+}[Q((X_t)_{t \in T})],
    \end{equation}
    \begin{equation}\label{subind}
    \hspace{0.3cm} 2. \hspace{0.2cm} \mathbb{E}_{+}[P((X_t)_{t \in T_1})Q((X_t)_{t \in T_2})]= \mathbb{E}_{+}[P((X_t)_{t \in T_1})] \cdot \mathbb{E}_{+}[Q((X_t)_{t \in T_2})],
    \end{equation}
    \begin{equation}\label{cseplus}
    \hspace{1cm} 3. \hspace{0.2cm} \mathbb{E}_{+}[W((X_t)_{t \in T})] \leq c(W) \cdot \sqrt{\mathbb{E}_{+}[W^2((X_t)_{t \in T})]},
    \end{equation}
    where \(P,Q,W\) are polynomials with real-valued coefficients in the random variables given by their arguments, the coefficients of \(W\) are nonnegative, \(T_1,T_2 \subset T, T_1 \cap T_2=\emptyset,\) \(c(W) \in (0,\infty).\) %\textcolor{red}{hyperlinks}
\end{lemma}

\textbf{Remarks:} (\ref{subadd}) (i.e., sublinearity) easily entails that \(\mathbb{E}_{+}\) is a seminorm, (\ref{subind}) is an analogue of factorization of expectations of products of independent random variables, and (\ref{cseplus}) is a weak version of Cauchy-Schwarz inequality. It must be said that the nonnegativity condition on \(W\) cannot be entirely discarded since for 
\[W(X,Y)=\sqrt{2}X^2Y^2+X^3-XY^2,\]
the following hold
\[\mathbb{E}_{+}[W(X,Y)]=\sqrt{2} \cdot\mathbb{E}[X^2] \cdot \mathbb{E}[Y^2]+2\mathbb{E}[|X|^3],\]
\[\mathbb{E}_{+}[W^2(X,Y)]=5\mathbb{E}[X^6]+3\mathbb{E}[X^2]\cdot \mathbb{E}[Y^4]+8\sqrt{2} \cdot \mathbb{E}[|X|^5] \cdot \mathbb{E}[Y^2]+12\sqrt{2} \cdot \mathbb{E}[|X|^3] \cdot \mathbb{E}[Y^4],\]
whereby (\ref{cseplus}) cannot be true for all random variables \(X,Y\) (\((cX,cY)\) with \(c \geq c(X,Y)\) will fail so long as \(XY \neq 0,\) and \(\mathbb{E}[X^6]+\mathbb{E}[Y^4]<\infty\)). Last but not least, under the common convention \(0 \cdot \infty=0\) for expectations of nonnegative random variables, \(\mathbb{E}_0\) can be also defined when the random variables \((X_t)_{t \in T}\) have some moments infinite, and the properties above remain valid (the range of \(\mathbb{E}_0\) will be \([0,\infty]\)).

\begin{proof}
    %Similarly to \(\mathbb{E}[|\cdot|],\) the degenerate cases \(\mathbb{E}_{+}[P((X_t)_{t \in T})]=\infty\) or \(\mathbb{E}_{+}[Q((X_t)_{t \in T})]=\infty\) are easy to check for all claims under the convention \(0 \cdot \infty=0.\) Suppose next both quantities are finite.
    \par
    \(1.\) Inequality (\ref{subadd}) ensues from
    \[\mathbb{E}_{+}[a\prod_{i \in I}{X_i^{m_i}}+b\prod_{i \in I}{X_i^{m_i}}]=|a+b| \cdot \prod_{i \in I}{(m_i-1)\mathbb{E}[|X_i|^{m_i}]} \leq\]
    \[\leq (|a|+|b|)\cdot \prod_{i \in I}{(m_i-1)\mathbb{E}[|X_i|^{m_i}]}=\mathbb{E}_{+}[a\prod_{i \in I}{X_i^{m_i}}]+\mathbb{E}_{+}[b\prod_{i \in I}{X_i^{m_i}}],\]
    and linearity of \(\mathbb{E}_{+}\) when the arguments share no monomials (i.e., no monomial of positive degree has positive coefficient in at least two of the arguments).
    \par
    \(2.\) This follows from linearity of \(\mathbb{E}_{+}\) when the arguments share no monomials alongside 
    \[\mathbb{E}_{+}[\prod_{t \in T_1}{X^{a_t}_t} \cdot \prod_{t \in T_2}{X^{b_t}_t}]=\mathbb{E}_{+}[\prod_{t \in T_1}{X^{a_t}_t}] \cdot \mathbb{E}_{+}[\prod_{t \in T_2}{X^{b_t}_t}],\]
    due to \(T_1 \cap T_2=\emptyset.\)% yield (\ref{subind}). 
    \par
    \(3.\) Let
    \[W((X_t)_{t \in T})=\sum_{1 \leq i \leq n}{a_iM_i((X_t)_{t \in T})}\]
    with \(a_i>0,\) and \(M_i\) %monic polynomials that are 
    monomials. Since \(\mathbb{E}_{+}\) is additive on \(\mathbb{R}_{\geq 0}[(X_t)_{t \in T}],\)
    \[(\mathbb{E}_{+}[W((X_t)_{t \in T})])^2=\sum_{1 \leq i,j \leq n}{a_ia_j\mathbb{E}_{+}[M_i((X_t)_{t \in T})] \cdot \mathbb{E}_{+}[M_j((X_t)_{t \in T})]},\]
    \[\mathbb{E}_{+}[W^2((X_t)_{t \in T})]=\sum_{1 \leq i,j \leq n}{a_ia_j\mathbb{E}_{+}[M_i((X_t)_{t \in T})M_j((X_t)_{t \in T})]},\]
    and it suffices to show
    \begin{equation}\label{submulttep}
        \mathbb{E}_{+}[M_i((X_t)_{t \in T})] \cdot \mathbb{E}_{+}[M_j((X_t)_{t \in T})] \leq c(W) \cdot \mathbb{E}_{+}[M_i((X_t)_{t \in T})M_j((X_t)_{t \in T})].
    \end{equation}
    By letting 
    \begin{equation}\label{cw}
        c(W)=\max{(1,-1+\max_{1 \leq i \leq n, t \in T}{\alpha_{ij}})},
    \end{equation}
    where \(M_i((X_t)_{t \in T})=\prod_{t \in T}{X_t^{\alpha_{it}}},\) %(\(1\) appears in (\ref{cw}) to guarantee \(c(W) \geq 1\)), 
    justifying
    \[(a-1)\mathbb{E}[|X|^{a}] \cdot (b-1) \mathbb{E}[|X|^{b}] \leq (\max{(a,b)-1)} \cdot (a+b-1) \cdot \mathbb{E}[|X|^{a+b}]\]
    for \(a,b \in \mathbb{N}\) is enough (\(c(W) \geq 1\) yields the inequality when \(M_i\) and \(M_j\) share no monomial factor). To see this, note that Lyapunov's inequality gives 
    \[\mathbb{E}[|X|^{a}] \cdot \mathbb{E}[|X|^{b}] \leq (\mathbb{E}[|X|^{a+b}])^{a/(a+b)} \cdot (\mathbb{E}[|X|^{a+b}])^{b/(a+b)}=\mathbb{E}[|X|^{a+b}],\] 
    and %for \(a \geq b,\)
    \[(a-1)(a+b-1)-(a-1)(b-1)=(a-1)a \geq 0.\]
\end{proof}

\subsection{Products of Entries via \(\mathbb{E}_+\)}\label{subsect41}

The goal is showing Lemma~\ref{lemmaprod} holds under no symmetry assumption (this extension is needed for the proof of Proposition~\ref{proptr} in the forthcoming subsection). Similarly to the argument in subsection~\ref{proptrsect4}, the result on \(A_{1,o}\) (Lemma~\ref{lemmaprode}) will be deduced from its analog statement for \(A=(nq)^{-1/2}\sum_{1 \leq l \leq q}{X_lX_l^T}\) (Lemma~\ref{lemmaprodhelper2}). 

\begin{lemma}\label{lemmaprode}
For \(D=A_{1,o},Q \in \mathbb{N}, (i_{hj})_{1 \leq h \leq Q, 1 \leq j \leq L_h} \in \{1,2,\hspace{0.05cm}...\hspace{0.05cm},n\},(L_h)_{1 \leq h \leq Q},(\alpha_{hr})_{1 \leq h \leq Q,1 \leq r \leq L_q} \subset \mathbb{N},\) %the following holds
\begin{equation}\label{entryineqgen2}
         \mathbb{E}_+[\prod_{1 \leq h \leq Q}(D^{\alpha_{h1}})_{i_{h1}i_{h2}}(D^{\alpha_{h2}})_{i_{h2}i_{h3}}...(D^{\alpha_{hL_h}})_{i_{hL_h}i_{h1}}] \leq K \cdot C(\alpha) \cdot n^{Q-|\{i_{hj}, 1 \leq h \leq Q, 1 \leq j \leq L_h\}|}
     \end{equation}
where \(K=\max_{1 \leq i \leq q,1 \leq j \leq n}{\mathbb{E}[X_{ij}^{2\alpha}]},\) \(\alpha=\sum_{1 \leq h \leq Q, 1 \leq j \leq L_h}{\alpha_{hj}},\) \(C(\alpha) \in (0,\infty).\)
\end{lemma}

%\textcolor{red}{ADD REMARK ABOUT TIGHTNESS WHEN ALL VERTICES ARE PAIRWISE DISTINCT}

\begin{proof}
    Let %\(\mathbb{R}[(X_t)_{t \in T}]:=\mathbb{R}[(X_{ij})_{1 \leq i \leq n, 1 \leq j \leq p}],\) and take \(P_1,P_2 \in \in \mathbb{R}_{\geq 0}[(X_t)_{t \in T}]\)
    \[P_1=\prod_{1 \leq h \leq Q}(A^{\alpha_{h1}})_{i_{h1}i_{h2}}(A^{\alpha_{h2}})_{i_{h2}i_{h3}}...(A^{\alpha_{hL_h}})_{i_{hL_h}i_{h1}},\]
    \[P_2=\prod_{1 \leq h \leq Q}(D^{\alpha_{h1}})_{i_{h1}i_{h2}}(D^{\alpha_{h2}})_{i_{h2}i_{h3}}...(D^{\alpha_{hL_h}})_{i_{hL_h}i_{h1}}\]
    for \(A=(nq)^{-1/2}\sum_{1 \leq l \leq q}{X_lX_l^T}.\)
    Lemma~\ref{lemmaprodhelper2} below yields
    \[\mathbb{E}_{+}[P_1] \leq  K \cdot C(\alpha) \cdot n^{Q-|\{i_{hj}, 1 \leq h \leq Q, 1 \leq j \leq L_h\}|}.\]
    Because \(\mathbb{E}_+\) is linear on \(\mathbb{R}_{\geq 0}[(X_t)_{t \in T}],\) 
    it is immediate that 
    \[P_1,P_2,P_1-P_2 \in \mathbb{R}_{\geq 0}[(X_t)_{t \in T}],\] 
    %for \((X_t)_{t \in T}:=(X_{ij})_{1 \leq i \leq p, 1 \leq j \leq n},\) 
    whereby
    \[\mathbb{E}_{+}[P_2]=\mathbb{E}_{+}[P_1]-\mathbb{E}_{+}[P_1-P_2] \leq \mathbb{E}_{+}[P_1].\]
    This concludes the proof.
\end{proof}

Similarly to Lemma~\ref{lemmaprod}, the bound is tight when \((i_{hj})_{1 \leq h \leq Q, 1 \leq j \leq L_h}\) are pairwise distinct (the rationale is identical due to linearity of \(\mathbb{E}_{+}\) on \(\mathbb{R}_{\geq 0}[(X_t)_{t \in T}]:\) see the remarks after the proof of the lemma). It remains now to justify the following result to complete the desired extension.

\begin{lemma}\label{lemmaprodhelper2}
For \(A=(nq)^{-1/2}\sum_{1 \leq l \leq q}{X_lX_l^T},\) %with \((X_i)_{1 \leq i \leq q} \subset \mathbb{R}^{n}.\) Then %the following holds
%\begin{equation}\label{entryineqgen2}
\begin{equation}\label{entryineqgenhelp2}
         \mathbb{E}_+[\prod_{1 \leq h \leq Q}(A^{\alpha_{h1}})_{i_{h1}i_{h2}}(A^{\alpha_{h2}})_{i_{h2}i_{h3}}...(A^{\alpha_{hL_h}})_{i_{hL_h}i_{h1}}] \leq K \cdot C(\alpha) \cdot n^{Q-|\{i_{hj}, 1 \leq h \leq Q, 1 \leq j \leq L_h\}|},
     \end{equation}
when \(Q \in \mathbb{N}, (i_{hj})_{1 \leq h \leq Q, 1 \leq j \leq L_h} \in \{1,2,\hspace{0.05cm}...\hspace{0.05cm},n\},(L_h)_{1 \leq h \leq Q},(\alpha_{hr})_{1 \leq h \leq Q,1 \leq r \leq L_q} \subset \mathbb{N},\) where %\textcolor{green}{\textbf{HERE}}
\[K=\max_{1 \leq i \leq q,1 \leq j \leq n}{\mathbb{E}[X_{ij}^{2\alpha}]}, \hspace{0.5cm}\alpha=\sum_{1 \leq h \leq Q, 1 \leq j \leq L_h}{\alpha_{hj}}, \hspace{0.5cm} C(\alpha) \in (0,\infty).\]
\end{lemma}

\begin{proof}
The argument is similar to that for Lemma~\ref{lemmaprodhelper}, and solely the differences between the two are treated. %The dependence on the moments of \((X_{ij})\) remains at most \(K,\) and so i %\textcolor{red}{use induction to show this: if there is an edge of even multiplicity, then idem; else, use edge reductions to show each odd edge give an extra n saving; so at the end, there will be just fixed vertices and assigned integers to choose}
\par
Case \((i)\) does not change. Assume next \((ii)\) holds. If \(X_{s_{111}i_{11}}\) has even multiplicity, then the rationale remains valid (i.e., use induction on \(\alpha\)). Suppose next its multiplicity is odd: independence gives it is \(2m+1\) with \(m \in \mathbb{N}.\) It is shown first that after merging \(2m\) of the edges, there is a saving of at least \(C(\alpha)n^{-1}\) and a copy of \(X_{s_{111}i_{11}}\) persists in the product. Before tackling this claim, notice it suffices to derive the conclusion: the edges remaining at the end of these procedures are those with odd multiplicity, and since each interior vertex becomes fixed (by repeating the edge merges for all the monomials forming the product giving the contribution of the configuration of interest), solely the assigned integers remain to be chosen and the savings can account for this. In both cases (all edge multiplicities even or at least one odd), the procedure below bounds each contribution \(\mathbb{E}[\prod_{(i,j) \in I}{X_{ij}^{a_{ij}}}]\) with \((a_{ij})_{(i,j) \in I} \subset \mathbb{N}\) by
\[\prod_{(i,j) \in I}{(\mathbb{E}[|X_{ij}|^{a_{ij}}] \cdot \chi_{a_{ij} \geq 2})} \geq (2\alpha-1)^{-(2\alpha-1)} \cdot \mathbb{E}_+[\prod_{(i,j) \in I}{X_{ij}^{a_{ij}}}],\] 
giving the result for \(\mathbb{E}_+\) (by virtue of this operator being linear on \(\mathbb{R}_{\geq 0}[(X_t)_{t \in T}]\)) once the aforesaid claim is justified.
%while the moment contribution contributes at %(furthermore, this yields the contribution of such summands is at most \(C(\alpha)n^{-1}\) times the desired bound due to each assigned vertex being incident with at least two distinct vertices of the cycle: recall that \(A_{ii}=0\) for \(1 \leq i \leq n\)). 
\par
Return to showing there is an additional \(n^{-1}\) factor for the random variables of odd multiplicities: if there exists an edge that is also a loop, then the same rationale as for (\ref{merge3}) can be employed and the saving is immediate (the assigned integer \(s_{111}\) does not need to be chosen). Else, all pairs have edges with distinct endpoints. Let \(\alpha,\beta\) be the number of such edges \((r_{hjt},r_{hj(t+1)})\) with \(r_{hjt}=i_{11}\) and \(r_{h(jt+1)}=i_{11},\) respectively (take \(r_{hj0}:=i_{hj},r_{hj\alpha_{hj}}:=i_{h(j+1)}\)): no edge falls within both categories, whereby \(\alpha+\beta \geq 3\) is odd, and thus, the edges in the first pair can be assumed to have the same orientation (i.e., the first or second vertex is \(i_{11}\)). It suffices to show such merge yields a saving of \(n^{-1}.\)
\par
\(I.\) Since the edges have the same orientation, (\ref{merge1}) must occur. When the two edges are the last ones in the cycle, then there is a saving of at least \(q \geq n\) because \(s_{111}\) does not need to be selected (an edge with associated integer \(s_{111}\) survives all the merges). Otherwise, the saving occurs as (\ref{bdm1}) continues to hold.
\par
\(II.\) The saving of \(n^{-1}\) was already shown to exist (i.e., see (\ref{caseii})).
\newline
The proof is now complete.%\textcolor{red}{\textbf{the pairs must be chosen one at a time because orientations can change with each merge}}
\end{proof}

Lastly, note that the remarks stated after the proof of Lemma~\ref{lemmaprodhelper} remain valid by virtue of linearity of \(\mathbb{E}_{+}\) on \(\mathbb{R}_{\geq 0}[(X_t)_{t \in T}].\)

\subsection{Products of Traces via \(\mathbb{E}_+\)}\label{subsect42}

The goal is justifying Proposition~\ref{proptr} in full generality.

\begin{proof}[Proof of Proposition~\ref{proptr}]
Since %\textcolor{red}{\textbf{eplus already in the lemma, so correct refs to it}}
\begin{equation}\label{abse}
    |\mathbb{E}[X]|=\max{(\mathbb{E}[X],\mathbb{E}[-X])}, \hspace{0.5cm} \mathbb{E}_{+}[P((X_t)_{t \in T})]=\mathbb{E}_{+}[-P((X_t)_{t \in T})],
\end{equation}
it suffices to show (\ref{eqtr}) holds when \(\mathbb{E}\) is replaced by \(\mathbb{E}_+\) insomuch as
\begin{equation}\label{domplus}
    |\mathbb{E}[P((X_t)_{t \in T})]| \leq \mathbb{E}_{+}[P((X_t)_{t \in T})]:
\end{equation}
linearity of expectation and linearity of \(\mathbb{E}_{+}\) for polynomials that share no monomials give it is enough to consider \(P((X_t)_{t \in T})=a\prod_{i \in I}{X_i^{m_i}},\) in which case
\[|\mathbb{E}[P((X_t)_{t \in T})]|=|a|\prod_{i \in I}{|\mathbb{E}[X_i^{m_i}]|} \leq |a|\prod_{i \in I}{(m_i-1)\mathbb{E}[|X_i|^{m_i}]}=\mathbb{E}_{+}[P((X_t)_{t \in T})]\]
insofar as both sides vanish when \(\min_{i \in I}{m_i}=1\) from \(\mathbb{E}[X_i]=0,\) and otherwise,  \(\min_{i \in I}{m_i} \geq 2\) whereby \(m_i-1 \geq 1\) for all \(i \in I.\) The goal becomes showing
\begin{equation}\label{eplus}
    \mathbb{E}_{+}[tr(A_{11}A_{12}...A_{1s_1})tr(A_{21}A_{22}...A_{2s_2})...tr(A_{L1}A_{L2}...A_{Ls_L})] \leq K \cdot C(S) \cdot n^{L}
\end{equation}
with the product of traces seen as a polynomial in \((X_{ij})_{1 \leq i \leq n,1 \leq j \leq p}:\) similarly to the arguments in section~\ref{sect3}, the dependence on \(K\) can be seen to be at most linear, and its value will be dropped for ease of presentation.
\par
If \(A_{jl}=A_{11}\) for all \(1 \leq j \leq L, 1 \leq l \leq s_j,\) then (\ref{eplus}) follows from Lemma~\ref{lemmaprode} %: its proof yields a bound for \(\mathbb{E}_{+}\) rather than just for \(\mathbb{E}\) since it bounds the terms \((nq)^{-m/2}\prod_{i \in I}{\mathbb{E}[X_i^{m_i}]}\) whose contributions are nontrivial, i.e., \(m_i \geq 2\) for all \(i \in I\) by 
%\[(nq)^{-m/2}\prod_{i \in I}{\mathbb{E}[|X_i|^{m_i}]}= \prod_{i \in I}{(m_i-1)^{-1}} \cdot \mathbb{E}_{+}[(nq)^{-m/2}\prod_{i \in I}{X_i^{m_i}}] \geq (2S-1)^{-2S} \cdot \mathbb{E}_{+}[(nq)^{-m/2}\prod_{i \in I}{X_i^{m_i}}],\]
and reasoning as in the symmetric case in subsection~\ref{proptrsect} yields the desired bound, i.e.,
\[\mathbb{E}_+[\prod_{1 \leq h \leq L}(A^{s_{h}})_{i_{h}i_{h}}] \leq C(S)\]
for \((i_1,i_2,\hspace{0.05cm}...\hspace{0.05cm}i_L) \in \{1,2,\hspace{0.05cm}...\hspace{0.05cm}n\}^L\) fixed, and
\[\mathbb{E}_{+}[tr(A_{11}A_{12}...A_{1s_1})tr(A_{21}A_{22}...A_{2s_2})...tr(A_{L1}A_{L2}...A_{Ls_L})]=\sum_{(i_1,i_2,\hspace{0.05cm}...\hspace{0.05cm},i_L)}{\mathbb{E}_{+}[\prod_{1 \leq h \leq L}(A^{s_{h}})_{i_{h}i_{h}}]}\]
as \(\mathbb{E}_{+}\) is linear on \(\mathbb{R}_{\geq 0}[(X_t)_{t \in T}].\)
Assume now that there are at least two distinct matrices among \((A_{jl})_{1 \leq j \leq L, 1 \leq l \leq s_j}.\)
\par
For \(D \in \{A_{jl}, 1 \leq j \leq L, 1 \leq l \leq s_j\},\) let \(c(D)\) be the number of clusters of \(D\) in the \(L\) products in (\ref{eplus}) (i.e., \(c(D)\) is the number of positive integers among \((\beta_{js})_{1 \leq s \leq t_j,1 \leq j \leq L}\) as defined by (\ref{clusterd}) with the clusters of \(D\) being the powers \((D^{\beta_{js}})_{1 \leq s \leq t_j,1 \leq j \leq L,\beta_{js}>0}\)). The claim (\ref{eplus}) will be justified by induction on 
\begin{equation}\label{gammadef}
    \gamma=1+\sum_{1 \leq j \leq L, 1 \leq l \leq s_j}{(c(A_{jl})-1)} \in \mathbb{N}.
\end{equation}
Consider first the base case \(\gamma=1:\) this corresponds to each matrix having solely one cluster. Start by noting that for every \(\alpha \in \mathbb{N}\) and \(D \in \{A_{jl}, 1 \leq j \leq L, 1 \leq l \leq s_j\},\)
\begin{equation}\label{eneplus}
    \mathbb{E}_{+}[(D^{\alpha})_{ij}] \leq C(\alpha)n^{-\chi_{i\ne j}}:
\end{equation}
if \(i=j,\) this follows from Lemma~\ref{lemmaprode} (%recall \(\mathbb{E}\) can be replaced by \(\mathbb{E}_{+},\) and  
\(Q=1,|\{i\}|=1\)), while for \(i \ne j,\) the aforesaid lemma and the Cauchy-Schwarz analog (\ref{cseplus}) give
\[\mathbb{E}_{+}[(D^{\alpha})_{ij}] \leq C(\alpha)\sqrt{\mathbb{E}_{+}[((D^{\alpha})_{ij})^2]} \leq C'(\alpha) \cdot n^{-1/2}\]
insofar as \(W((X_{rs})_{1 \leq r \leq n, 1\leq s \leq p})=(D^{\alpha})_{ij}\) has nonnegative coefficients, \(c(W) \leq 1+2\alpha\) from its definition (\ref{cw}), and \(Q=1,|\{i,j\}|=2\) yield the factor \(n^{-1/2}\) in the final bound; lastly, \(n^{-1/2}\) can be changed to \(n^{-1}\) by increasing \(C'(\alpha)\) due to \(\mathbb{E}_{+}\) being a Laurent series in \(n.\) Return now to (\ref{eplus}): since each matrix has only a cluster, it follows that the \(L\) products are independent, and by virtue of the factorization (\ref{subind}), it suffices to show that 
\[\mathbb{E}_{+}[tr(D_1^{\kappa_1}D_2^{\kappa_2}...D_r^{\kappa_r})] \leq C(\kappa) \cdot n\]
for \(\kappa=\sum_{1 \leq j \leq r}{\kappa_j},\) \((\kappa_j)_{1 \leq j \leq r} \subset \mathbb{N},\) and \((D_j)_{1 \leq j \leq r}\) pairwise distinct. Linearity of \(\mathbb{E}_+\) on \(\mathbb{R}_{\geq 0}[(X_t)_{t \in T}]\) and (\ref{subind}) yield
\[\mathbb{E}_{+}[tr(D_1^{\kappa_1}D_2^{\kappa_2}...D_r^{\kappa_r})]=\sum_{(i_1,i_2,\hspace{0.05cm}...\hspace{0.05cm},i_r)}{\mathbb{E}_{+}[(D_1^{\kappa_1})_{i_1i_2}(D_2^{\kappa_2})_{i_2i_3}...(D_r^{\kappa_r})_{i_ri_1}]}=\]
\[=\sum_{(i_1,i_2,\hspace{0.05cm}...\hspace{0.05cm},i_r)}{\mathbb{E}_{+}[(D_1^{\kappa_1})_{i_1i_2}] \cdot \mathbb{E}_{+}[(D_2^{\kappa_2})_{i_2i_3}] \cdot ... \cdot \mathbb{E}_{+}[(D_r^{\kappa_r})_{i_ri_1}]}.\]
Proceed by induction on \(r:\) the base case \(r=1\) follows from (\ref{eneplus}). Suppose next \(r \geq 2.\) If there exists \(1 \leq u \leq r\) with \(i_u=i_{u+1}\) (where \(i_{r+1}:=i_r\)), then use the induction hypothesis for \(r-1\) alongside (\ref{eneplus}) via
\[\sum_{(i_l)_{l \leq r},i_u=i_{u+1}}{\mathbb{E}_{+}[(D_1^{\kappa_1})_{i_1i_2}] \cdot \mathbb{E}_{+}[(D_2^{\kappa_2})_{i_2i_3}] \cdot ... \cdot \mathbb{E}_{+}[(D_r^{\kappa_r})_{i_ri_1}]} \leq C(\kappa-1)\sum_{(i_l)_{l \leq r, l \ne u}}{\prod_{1 \leq w \leq r,w \neq u}{\mathbb{E}_{+}[(D_w^{\kappa_w})_{i_wi_{w+1}}]}}.\]
Else, \(i_u \neq i_{u+1}\) for \(1 \leq u \leq r,\) and (\ref{eneplus}) gives
\[\sum_{(i_l)_{l \leq r},i_1 \neq i_2 \neq ... \neq i_{r} \ne i_1}{\mathbb{E}_{+}[(D_1^{\kappa_1})_{i_1i_2}] \cdot \mathbb{E}_{+}[(D_2^{\kappa_2})_{i_2i_3}] \cdot ... \cdot \mathbb{E}_{+}[(D_r^{\kappa_r})_{i_ri_1}]} \leq C(\kappa)\sum_{(i_l)_{l \leq r}}{n^{-r}}= C(\kappa).\]
This completes the induction on \(r,\) and the proof for the base case \(\gamma=1.\)
\par
Proceed with \(\gamma \geq 2:\) this entails there exists a matrix \(D\) with at least two clusters. Take such a matrix \(D:\) the previous decomposition (\ref{finalexp}) continues to hold due to linearity of \(\mathbb{E}_+\) on \(\mathbb{R}_{\geq 0}[(X_t)_{t \in T}]\) and (\ref{subind}), making the quantity of interest
\begin{equation}\label{finalexpp}
    \sum_{(i_l)_{l \leq 2T}}{\mathbb{E}_{+}[(D^{
    \alpha_1
    })_{i_1i_2}(D^{\alpha_2})_{i_3i_4}...(D^{\alpha_T})_{i_{2T-1}i_{2T}}] \cdot \mathbb{E}_{+}[(P_1)_{i_0i_1}(P_2)_{i_2i_3}...(P_T)_{i_{2T}i_{2T-2t_j}}]}.
\end{equation}
Consider the vertices \((r_{jl})_{j,l}\) giving
\[(D^{\alpha_j})_{i_{2j-1}i_{2j}}=\sum_{(r_{jl})_{1 \leq l \leq \alpha_j-1}}{D_{i_{2j-1}r_{j1}}D_{r_{j1}r_{j2}}...D_{r_{j(\alpha_j-1)}i_{2j}}}.\]
It is assumed next that
\begin{equation}\label{disjri}
    \{r_{jl},1 \leq j \leq T,1 \leq l \leq \alpha_j-1\} \cap \{i_j, 1 \leq j \leq 2T\}=\emptyset:
\end{equation}
to accomplish this, when there exists \(r_{jl}=i_{k}\) for some \(j,l,k,\) replace \(D^{\alpha_j}\) by \(D^{l}L^2D^{\alpha_j-l}\) where \(L \overset{d}{=} D\) is independent of \(\{A_{j'l'}, 1 \leq j' \leq L, 1 \leq l' \leq s_{j'}\}.\) Such a procedure shrinks the value of \(\mathbb{E}_{+}\) by a factor of \(1-1/n\) due to
\[\mathbb{E}_{+}[(L^2)_{ij}]=\mathbb{E}_{+}[\sum_{1 \leq r \leq n}{D_{ir}D_{jr}}]=(1-1/n)\chi_{i=j}\]
(when \(i \neq j,\) each monomial in \(D_{ir}D_{jr}=(nq)^{-1}\sum_{s_1,s_2}{X_{s_1i}X_{s_2j}X_{s_1r}X_{s_2r}}\) will have a monomial \(X_{st}\) with a multiplicity \(1,\) and when \(i=j,\) because \(r \neq i,\) solely the monomials with \(s_1=s_2\) will make a contribution of \(\mathbb{E}_{+}[X_{s_1i}^2X_{s_1r}^2]=1\)). By repeating this augmentation for all such positions \(r_{jl}\) for matrices \(A_{j'l'}\) with \(c(A_{j'l'})>1,\) there will be at most \(S\) such iterations (each of the new matrices will have only one cluster, hence solely the original matrices can generate such augmentations), the desired property (\ref{disjri}) will hold, and \(\gamma\) will not increase (each addition will use a random matrix \(L\) independent of the existing ones, whereby \(c(L)=1\)): lastly, the parameter \(n\) can increase by at most \(S,\) for which it can be assumed that \(S \leq n\) (otherwise the claimed bound is immediate) and so \(n \leq n+S \leq 2n,\) allowing by a slight abuse of notation to preserve \(n.\)
\par
Return to the contribution of \(D:\) since \(c(D) \geq 2,\) it must be that \(T \geq 2.\) Consider next the (undirected) edges \((i_{2j-1}i_{2j})_{1 \leq j \leq T}.\)
\vspace{0.2cm}
\par
\textit{Case 1:} no two edges are incident. 
\par
Since no interior vertex equals \(i_{2j-1},\) it follows that \(i_{2j}=i_{2j-1}\) for all \(j \leq T\) (else, the monomials underlying the contributions will have a random variable whose multiplicity is \(1,\) making \(\mathbb{E}_+\) vanish). Let 
\[\kappa=|\{j: 1 \leq j \leq L,A_{j1}=A_{j2}=...=A_{js_j}=D\}|\]
be the number of initial products that are clusters of \(D.\) The induction hypothesis can be used after deleting all the clusters of \(D:\) \(\gamma\) shrinks by at least \(2,\) the remaining \(L-\kappa\) products are independent of \(D,\) continue to yield trace terms and contribute at most \(C(S-2)n^{L-\kappa},\) while the clusters of \(D,\) for a fixed choice of these \(L-\kappa\) products, contribute 
\[\sum_{(i_{2j-1})_{j \in T_1}}{\mathbb{E}_{+}[\prod_{j \in T_1}{(D^{\alpha_j})_{i_{2j-1}i_{2j-1}} \cdot \prod_{j \in T_2}{(D^{\alpha_j})_{i_{2j-1}i_{2j-1}}}}]} \leq C(S-2)n^{|T_1|}=C(S-2)n^{\kappa},\]
where \(T_1\) is the set of indices \(1 \leq j \leq T\) with the corresponding cluster \((D^{\alpha_j})_{i_{2j-1}i_{2j-1}}\) a product among the \(L\) original ones, and \(T_2=\{1 \leq j \leq T\}-T_1\) (this last inequality is a direct consequence of Lemma~\ref{lemmaprode}, applied to the product corresponding to any fixed tuple \((i_{2j-1})_{j \in T_1}\)).

\vspace{0.2cm}
\par
\textit{Case 2:} there are incident edges.
\par
Denote two such edges by  \(j_1j_2,j_2j_3,\) and denote by \(\kappa_1,\kappa_2\) the exponents of their corresponding clusters. Use now the analysis for the special case of Proposition~\ref{proptr} covered in subsection~\ref{proptrsect}: parts \((a),(b)\) continue to hold, and since they discard \(j_2\) and replace \(D^{\kappa_1},D^{\kappa_2}\) by \(D^{\kappa_1+\kappa_2},\) the induction hypothesis can be applied (the linearity of \(\mathbb{E}_{+}\) on \(\mathbb{R}_{\geq 0}[(X_{t})_{t \in T}]\) is used). What is left is part \((c):\) some other vertex being equal to \(j_2\) also allows using the induction hypothesis, and it remains to consider the case in which this does not occur. 
Since the chosen edges were arbitrary subject to being incident, it follows that the edges with equal endpoints are not incident with any other edge (otherwise the second case in part \((c)\) can be used for two such edges), and any vertex \(v\) for which \(vv\) is not among the edges will be incident to exactly two edges with distinct endpoints (it must be incident to at most \(2\) edges because otherwise the second case in part \((c)\) can be used for two such edges, and it must be incident to at least \(2\) edges because otherwise the products will have monomials of degree \(1,\) making their contributions trivial), whereby the edges with distinct endpoints can be arranged in cycles. Lastly, there must exist at least a cycle with length at least \(2\) (else, \textit{Case 1} can be used because all edges will be loops) and the rationale in part \((c)\) can be used (the rationale remains unchanged due to Lemma~\ref{lemmaprode} together with the remark on the tightness of the bound succeeding its proof, while the reduction in \(c(D)\) shrinks \(\gamma\) by at least \(1\) and allows using the induction hypothesis).
\vspace{0.2cm}
\par
The proof of the proposition is now complete.
\end{proof}

\subsection{Products of Mixed Traces via \(\mathbb{E}_+\)}\label{subsect43}
%Products of Mixed Traces via \(\mathbb{E}_0\)

What is left is Proposition~\ref{proptr4}. The rationale is almost identical to that in subsection~\ref{prodmt}, and solely the differences will be discussed. Replace \(\mathbb{E}[\cdot], |\mathbb{E}[\cdot]|, \mathbb{E}[|\cdot|]\) by \(\mathbb{E}_{+}[\cdot]\) for \(X_\mathcal{C},P_{12},\) which is possible due to (\ref{abse}) and (\ref{domplus}). 
\par
Lemma~\ref{lemmacs} below will replace inequality (\ref{csin}), the latter being used twice. The first application in (\ref{time1}) is a direct consequence of Lemma~\ref{lemmacs}, in which case 
\[M_j=(nq)^{-1/2}X_{sr}X_{sj}, \hspace{0.5cm} Z_j=\Tilde{X}(B_{jr}) \hspace{0.5cm} (1 \leq j \leq n, j \neq r),\]
and \(C(M,Z) \leq 1+(2S)^{2S}.\)
\par
Consider now the second application, i.e., (\ref{time2}). If \(i \neq l,\) then \(X_{si}\) or \(X_{sl}\) appears in the contribution of \((M_2)_{r_1l}(M_1)_{r_1i}\) (otherwise one of them has multiplicity \(1\) in the overall product), whereby \(s\) can take at most \(C(S)\) values, and Lemma~\ref{lemmacs} can be applied anew (by splitting the sum into at most \(C(S)\) ones) yielding an additional multiplicative cost that is at most \(C(S)\) \(-\) the rest of the argument remains unchanged since inequality (\ref{xineq}) continues to hold once the final bound is multiplied by \(8.\) Else, \(i=l,\) and Lemma~\ref{lemmacs} can be applied anew by taking 
\[M_{i,r_1,s}=(nq)^{-1}X^2_{si}X^2_{sr_1}, \hspace{0.5cm} Z_{i,r_1,s}=(M_2^T)_{ir_1}(M_1)_{r_1i} \hspace{0.5cm} (1 \leq i,r_1 \leq n,1 \leq s \leq q),\] 
and the bound becomes
\[2^{2/2} \cdot C(M,Z) \cdot \sqrt{\mathbb{E}_+[\sum_{i,r_1,s}{M_{i,r_1,s}^2}] \cdot \mathbb{E}_+[\sum_{i,r_1,s}{Z_{i,r_1,s}^2}]} \leq\]
\[\leq 2(1+(2S)^{2S}) \cdot \sqrt{(nq)^{-2}\mathbb{E}_+[\sum_{i,r_1,s}{X^4_{si}X^4_{sr_1}}] \cdot q \cdot \mathbb{E}_+[\sum_{i,r_1}{((M_2^T)_{ir_1}(M_1)_{r_1i}})^2]} \leq\]
\[\leq 2(1+(2S)^{2S}) \cdot \sqrt{(nq)^{-2} \cdot n^2q \cdot 9\max_{i,j}{\mathbb{E}[X_{ij}^8]} \cdot q \cdot C(S)n}=C'(S) \cdot n^{1/2}\]
by using that \(\mathbb{E}_+[tr(N)] \leq C(S)n.\) Similarly to before, the factor \(n^{1/2}\) can be dropped from the bound at the cost on increasing \(C'(S)\) as the quantity of interest is a finite Laurent series in \(n.\)
\par
Lastly, inequality (\ref{submultt}) can be modified to
\[\sum_{\mathcal{C} \in \mathcal{I}_2}{\mathbb{E}_+[X_\mathcal{C}] \cdot \mathbb{E}_+[P_{12}]} \leq (1+4S)\sum_{\mathcal{C} \in \mathcal{I}_2}{\mathbb{E}_+[X_\mathcal{C}P_{12}]}\]
by virtue of (\ref{submulttep}). %Lastly, inequality (\ref{xineq}) remains valid once the final bound is multiplied by \(8.\)  

\begin{lemma}\label{lemmacs}
    Suppose \((Z_i)_{1 \leq i \leq q} \subset \mathbb{R}_{\geq 0}[(X_t)_{t \in T}],\)
    and assume \((M_i)_{1 \leq i \leq q} \subset \mathbb{R}_{\geq 0}[(X_t)_{t \in T}]\) are scalar multiples of monomials, each being divisible by at most \(K\) elements among \((X_t)_{t \in T}.\) Then
    \begin{equation}\label{monoz}
        \mathbb{E}_+[\sum_{1 \leq i \leq q}{M_iZ_i}] \leq 2^{K/2} \cdot C(M,Z)\sqrt{ \mathbb{E}_+[\sum_{1 \leq i \leq q}{M_i^2}] \cdot \mathbb{E}_+[\sum_{1 \leq i \leq q}{Z_i^2}]}
    \end{equation}
    where \(C(M,Z)=c_2(\sum_{1 \leq i \leq q}{M_iZ_i})\) with \(c_2(\sum_{I \subset T}{a_I\prod_{i \in I}{X_i^{m_i}}})=1+\max_{I \subset T: a_I>0}{\prod_{i \in I}{(m_i-1)}}.\) %given by (\ref{cw}).
\end{lemma}

\begin{proof}
    Let 
    \[Z_i=\sum_{j \in J}{b_{ij}N_j}, \hspace{0.5cm} M_i=a_i\prod_{l \in S_i}{X_l^{m_{il}}}\] 
    with \(b_{ij} \geq 0,\) \(a_i \geq 0,\) \((N_j)_{j \in J} \subset \mathbb{R}[(X_t)_{t \geq 0}]\) monic monomials, \(\cup_{1 \leq i \leq q}{S_i} \subset T,\) and \((m_{il})_{1 \leq i \leq q, l \in S_i} \subset \mathbb{N}.\) 
    \par
    For \(1 \leq i \leq q,\) partition the monomial terms \((N_j)_{b_{ij}>0}\) in \(Z_i\) into \(2^{|S_i|}\) classes according to their greatest common divisor with \(\prod_{l \in S_i}{X_l},\) and denote this partition \((C(i,S'))_{S' \subset S_i}.\) By virtue of the definition of \(\mathbb{E}_+,\) in \(C(i,S')\) solely the elements of the form 
    \[\prod_{l \in S'}{X_l^{1+m_l}} \cdot \prod_{l \in T'}{X_l^{m'_l}}\] 
    with \(T' \cap S'=\emptyset,\) \((m_l)_{l \in S'} \subset \mathbb{Z}_{\geq 0}, \min_{l \in T'}{m'_l} \geq 2\) make a contribution to the left-hand side of (\ref{monoz}): denote this subclass by \(C_2(i,S').\) Hence %In light of this, %the quantity of interest is
    \[\mathbb{E}_+[\sum_{1 \leq i \leq q}{M_iZ_i}]=\sum_{1 \leq i \leq q, j \in C(i,S'_i),S'_i \subset S_i}{\mathbb{E}_{+}[M_ib_{ij}N_j]}=\sum_{1 \leq i \leq q, j \in C_2(i,S'_i),S'_i \subset S_i}{\mathbb{E}_{+}[M_ib_{ij}N_j]} \leq\]
    \[\leq c(M,Z)\sum_{1 \leq i \leq q, j \in C_2(i,S'_i),S'_i \subset S_i}{\mathbb{E}[|M_i| \cdot b_{ij}|N_j|]}\]
     because \(\mathbb{E}_+[\prod_{i \in I}{X_i^{m_i}}]=\prod_{i \in I}{(m_i-1)} \cdot \mathbb{E}[|\prod_{i \in I}{X_i^{m_i}}|].\) Inequality (\ref{csin}) now yields
    \[\mathbb{E}_+[\sum_{1 \leq i \leq q}{M_iZ_i}] \leq c(M,Z) \sqrt{\mathbb{E}[\sum_{1 \leq i \leq q, S'_i \subset S_i}{M_i^2}] \cdot \mathbb{E}[\sum_{1 \leq i \leq q,S'_i \subset S_i}{(\sum_{j \in C_2(i,S'_i)}{b_{ij}|N_j|})^2}]} \leq\]
    \[\leq C(M,Z)\sqrt{2^{\max_{1 \leq i \leq q}{|S_i|}} \cdot \mathbb{E}_+[\sum_{1 \leq i \leq q}{M_i^2}] \cdot \mathbb{E}_+[\sum_{1 \leq i \leq q}{Z_i^2}]} \leq 2^{K/2} \cdot C(M,Z)\sqrt{\mathbb{E}_+[\sum_{1 \leq i \leq q}{M_i^2}] \cdot \mathbb{E}_+[\sum_{1 \leq i \leq q}{Z_i^2}]}\]
    insofar as
    \[\mathbb{E}_{+}[Z_i^2] \geq \mathbb{E}_+[\sum_{S'_i \subset S_i}{(\sum_{j \in C_2(i,S'_i)}{b_{ij}N_j})^2}] \geq \mathbb{E}[\sum_{S'_i \subset S_i}{(\sum_{j \in C_2(i,S'_i)}{b_{ij}|N_j|})^2}]\]
    by using linearity and \(\mathbb{E}_+[N_{j_1}N_{j_2}] \geq \mathbb{E}[|N_{j_1}N_{j_2}|]\) when \(j_1,j_2 \in C_2(i,S')\) (\(N_{j_1}N_{j_2}\) is a monomial with all factors of degree at least \(2\)).
\end{proof}

\addcontentsline{toc}{section}{References}
\section*{References}

    \begin{enumerate}
    \item\label{ahn} J. Ahn, J. Marron Ahn, K. Muller, and Y. Chin.  \textit{The high-dimension, low-sample-size geometric representation holds under mild conditions}, \textit{Biometrika}, \(94,\) \(3.\) pp. \(760-766,\) \(2007.\)

    \item\label{anderson} T. Anderson. \textit{Asymptotic Theory for Principal Component Analysis}, Annals of Mathematical Statistics, \(34(1),\) \(122-148,\) \(1963.\)

    \item\label{baietal} Z. Bai, J. Hu, J. Silverstein, and H. Zhou. \textit{Exact Separation of Eigenvalues of Large Dimensional Noncentral Sample Covariance Matrices}, Sci. China Math., \(2025,\) doi.org/10.1007/s11425-024-2399-3.
    
    \item\label{baisilvbook} 
    Z. Bai, and J. Silverstein. \textit{Spectral Analysis of Large Dimensional Random Matrices}, Springer Series in Mathematics, Second Edition, \(2010.\)

    \item\label{baisilvold} Z. Bai, and J. Silverstein. \textit{CLT for Linear Spectral Statistics of Large-Dimensional Sample Covariance Matrices}, The Annals of Probability, Vol. \(32,\) No. \(1A,\) \(553-605,\) \(2004.\)

    \item\label{baisilv2s}  Z. Bai, and J. Silverstein. \textit{Exact separation of eigenvalues of large dimensional sample covariance matrices}, Ann. Probab., \(27(3):1536-1555,\) \(1999.\)

    \item\label{baisilv1s} Z. Bai, and J. Silverstein. \textit{No eigenvalues outside the support of the limiting spectral distribution of large-dimensional sample covariance matrices}, Ann. Probab., \(26(1):316-345,\) \(1998.\)
     
     \item\label{baiyin} Z. Bai, and Y. Yin. \textit{Limit of the Smallest Eigenvalue of a Large Dimensional Sample Covariance Matrix}, The Annals of Probability, Volume \(21,\) No. \(3,\) \(1275-1294,\) \(1993.\)

    \item\label{baizhou} 
    Z. Bai, and W. Zhou. \textit{Large Sample Covariance Matrices without Independence Structures in Columns}, Statistica Sinica \(18\) \((2008),\) \(425-442.\)

    \item\label{bryson} J. Bryson, R. Vershynin, and H. Zhao. \textit{Marchenko-Pastur Law with Relaxed Independence Conditions}, Random Matrices: Theory and Applications, Vol. \(10,\) No. \(04\) \((2021).\)
    
    \item\label{recpaper} S. Diaconu. \textit{On Empirical Spectral Distributions for Random Tensor Product Models}, arxiv:2602.01242, \(2026.\)   
    
    \item\label{donoho} D. L. Donoho, and M. J. Feldman. \textit{Optimal Eigenvalue Shrinkage in the Semicircle Limit}, Ann. Statist. \(54(2):\) \(718-744\) (April \(2026\)). 

    \item\label{gotze1} F. Götze, and A. Tikhomirov. \textit{Limit theorems for spectra of positive random matrices under dependence}, Journal of Mathematical Sciences, Vol. \(133,\) No. \(3,\) \(2006.\)

    \item\label{gotze2} F. Götze, and A. Tikhomirov. \textit{Limit theorems for spectra of random matrices with martingale structure}, Theory of Probability and Its Applications, Vol. \(51,\) Iss. 1 \((2007).\)

    \item\label{hall} P. Hall, J. Marron Hall, and A. Neeman. \textit{Geometric representation of high-dimension, low sample size data}, \textit{Journal of the Royal Statistical Society},  Series B (Statistical Methodology), Vol. \(67,\) No. \(3,\) pp. \(427-444,\) \(2005.\)

    \item\label{depstruct} W. Hochstättler, W. Kirsch, and S. Warzel. \textit{Semicircle Law for a Matrix Ensemble with Dependent Entries}, Journal of Theoretical Probability \(29(3),\) January \(2014.\)
    
    \item\label{marchenkopastur}
    V. Marchenko, and L. Pastur. \textit{Distribution of Eigenvalues For Some Sets Of Random Matrices}, Math. USSR-Sbornik, Vol. \(1,\) no. \(94,\) \(1967.\)

    \item\label{jung} S. Jung and J. Marron. \textit{PCA Consistency in High Dimension, Low Sample Size Context}, \textit{The Annals of Statistics}, Vol. \(37,\) No. \(6B,\) \(4104-4130,\) \(2009.\)

    \item\label{nicasp} A. Nica, and R. Speicher. \textit{Lectures on the Combinatorics of Free Probability}, London Mathematical Society Lecture Note Series, No. 335 Cambridge University Press, \(2006.\)

    \item\label{p1r} W. Li, Z. Li, and J. Zhu. \textit{On spiked eigenvalues of a renormalized sample covariance matrix from multi-population}, arxiv.org/pdf/2409.08715, \(2024.\)

    \item\label{silv1} J. W. Silverstein. \textit{Strong convergence of the empirical distribution of eigenvalues of large dimensional random matrices}, J. Multivariate Anal. \(55,\) \(331-339,\) \(1995.\)

    \item\label{silv2} J. W. Silverstein, and Z. D. Bai. \textit{On the empirical distribution of eigenvalues of a class of large dimensional random matrices}, J. Multivariate Anal. \(54,\) \(175-192,\) \(1995.\)

    \item\label{wishart} J. Wishart. \textit{The generalised product moment distribution in samples from a normal multivariate population}, Biometrika, \(20A\) \((1-2),\) \(32-52,\) \(1928.\)

    \item\label{bainew} S. Zheng, Z. Bai, J. Yao, and H. Zhu.
    \textit{CLT for linear spectral statistics of large dimensional
    sample covariance matrices with dependent data}, arXiv:1708.03749, \(2016.\)

\end{enumerate}

\end{document}